\documentclass[a4paper,11pt,reqno]{amsart}

\usepackage{amsmath,amssymb,amsfonts,amsthm,mathrsfs, latexsym, textcomp,amscd}%
\usepackage{multirow}
\usepackage[toc,title]{appendix}
\usepackage{textcomp}
\usepackage{manyfoot}
\usepackage{booktabs}
\usepackage{algorithm}
\usepackage{algorithmicx}
\usepackage{algpseudocode}
\usepackage{listings}
\usepackage{graphicx}
\usepackage{upref, hyperref}
\usepackage{xcolor}
\usepackage{wrapfig}
\usepackage{enumitem} 
\usepackage[nameinlink]{cleveref}
\usepackage{microtype}
\usepackage{csquotes}

\usepackage{amsmath,amssymb}
\usepackage{tikz}
\usetikzlibrary{arrows.meta}

\allowdisplaybreaks[1]

\usepackage{longtable}

\usepackage[numbers]{natbib}

\usepackage[T1]{fontenc}
\usepackage{lmodern}

\usepackage[
  a4paper,
  left=2.5cm,
  right=2.5cm,
  top=3cm,
  bottom=3cm
]{geometry}

\hypersetup{
    colorlinks=true,
    linkcolor=blue,
    citecolor=green!60!black,
    urlcolor=blue
}

\makeatletter
\def\section{\@startsection{section}{1}%
  \z@{3.5ex plus 1ex minus .2ex}%
  {2.3ex plus .2ex}%
  {\centering\normalfont\large\bfseries}}
\makeatother

\makeatletter
\def\subsection{\@startsection{subsection}{2}%
  \z@{2.5ex plus 1ex minus .2ex}%
  {1.5ex plus .2ex}%
  {\normalfont\bfseries}}
\makeatother

\theoremstyle{plain}
\newtheorem{theorem}{Theorem}[section]
\theoremstyle{plain}
\newtheorem{lemma}[theorem]{Lemma}

\newtheorem{remark}{Remark}[section]

\crefname{cor}{corollary}{corollaries}
\Crefname{cor}{Corollary}{Corollaries}

\numberwithin{equation}{section}

\newcommand{\<}{\left\langle}
\renewcommand{\>}{\right\rangle}
\newcommand{\lp}{\left(}
\newcommand{\rp}{\right)}
\newcommand{\lb}{\left[}
\newcommand{\rb}{\right]}
\renewcommand{\{}{\left\lbrace }
\renewcommand{\}}{\right\rbrace }

\newcommand{\Be} {\begin{equation}}
\newcommand{\Ee} {\end{equation}}
\newcommand{\Nee} {\notag\end{equation}}
\newcommand{\bea} {\begin{eqnarray}}
\newcommand{\eea} {\end{eqnarray}}
\newcommand{\Bea} {\begin{eqnarray*}}
\newcommand{\Eea} {\end{eqnarray*}}

\newcommand{\abs}[1]{\left\vert#1\right\vert}

\newcommand{\norm}[1]{\left\Vert#1\right\Vert}

\newcommand{\De} {\Delta}
\newcommand{\la} {\lambda}
\newcommand{\rn}{\mathbb{R}^{N}}

\newcommand{\vp}{\varphi}

\newcommand{\grad}{\ensuremath{\nabla}}

\newcommand{\R}{\ensuremath{\mathbb{R}}}

\newcommand{\eps}{\varepsilon}
\newcommand{\dv}{\mathrm{~d} V_{\bn}}
\newcommand{\dvh}{\mathrm{~d} V_{\hn}}

\newcommand{\al} {\alpha}

\newcommand{\ga} {\gamma}

\newcommand{\La} {\Lambda}

\newcommand{\f}{\frac}

\newcommand{\bn}{\mathbb{B}^{N}}
\newcommand{\hn}{\mathbb{H}^{N}}

\numberwithin{equation}{section} \allowdisplaybreaks

\title[Berestycki-Lions-type problem]{A Berestycki-Lions-type scalar field equation on hyperbolic space}

\usepackage{enumitem}
\makeatletter
\let\@wraptoccontribs\wraptoccontribs
\makeatother

\mathchardef\mhyphen="2D

\author[Manna]{Atanu Manna}
\address[A. Manna]{Department of Mathematics, Indian Institute of Technology Hyderabad, Kandi, Sangareddy, Telangana, 502285, India.
    } 
	\email{mannaatanu98@gmail.com}

    \author[Manna]{Bhakti Bhusan Manna}
\address[B. B. Manna]{Department of Mathematics, Indian Institute of Technology Hyderabad, Kandi, Sangareddy, Telangana, 502285, India.
    } 
	\email{bbmanna@math.iith.ac.in}


\begin{document}

\begin{abstract}
In this work, we study the existence of positive solutions for a semilinear equation with a double-power nonlinearity on hyperbolic space $\mathbb{B}^N$:
\begin{equation*}
    -\Delta_{\mathbb{B}^N} u - \lambda u = |u|^{p-1}u - |u|^{q-1}u, \quad u \in H^1(\mathbb{B}^N),
\end{equation*}
 where $N \geq 3$ and $1<p<q<\infty$. Below the bottom of the spectrum, we prove that a positive energy solution exists if and only if the associated energy functional is negative for some function. This criterion yields the exact range $\Lambda(N,p,q) < \lambda < \lambda_1$ for existence, where $\Lambda(N,p,q)$ is a variational threshold and $\lambda_1$ is the bottom of the spectrum. Every such solution is radially symmetric and decreasing. Unlike the positive-mass problem on Euclidean space, we show that the range of $\lambda$ for the existence of solutions in the hyperbolic space need not be nonempty.
 
\end{abstract}
\maketitle
{\small\tableofcontents}

\section{Introduction}

The existence of positive finite-energy solutions to nonlinear scalar field equations depends on the interplay between the linear operator and the nonlinearity. In Euclidean space, the classical results of Berestycki and Lions provide a necessary and sufficient condition for the existence of positive solutions in terms of the primitive of the nonlinearity. On hyperbolic space, however, the positive bottom of the spectrum and the exponential growth of the volume form introduce additional restrictions. The purpose of this article is to identify the sharp spectral threshold for a scalar field equation with competing powers on hyperbolic space and to investigate how the resulting existence theory differs from its Euclidean counterpart.

\medskip

We consider the semilinear elliptic equation
\begin{align} \label{(1)}
 -\Delta_{\mathbb{B}^N} u - \lambda u = |u|^{p-1}u - |u|^{q-1}u, \quad u \in H^1(\mathbb{B}^N), \tag{$Eq_{\lambda,p,q}$} 
\end{align}
where $N \geq 3$, $\lambda \in \mathbb{R}$, and $1 < p <q < \infty$. Here $\bn$ denotes the Poincar\'{e} ball model of the $N$-dimensional hyperbolic space with constant sectional curvature $-1$, and $\De_{\bn}$ denotes the corresponding Laplace-Beltrami operator. We are interested in positive energy solutions, i.e., positive weak solutions belonging to $X = H^1(\bn) \cap L^{q+1}(\bn)$. Since $2 < p+1 < q+1$, interpolation inequality gives $X \subset L^{p+1}(\bn)$, so the associated energy for the equation \eqref{(1)} is well-defined on $X$. Throughout the article, we do not impose any upper restriction of the powers of nonlinear terms relative to the Sobolev critical exponent $2^* = \frac{2N}{N-2}$.

\medskip

This type of nonlinear scalar field equation in Euclidean space has been thoroughly studied. A fundamental contribution was made by Berestycki and Lions \cite{Berestycki_Lions_ARMA1}, who established the existence of positive ground-state solutions for a general class of nonlinear scalar field equations. Their results apply to the following equation:
\begin{equation}
   -\De u + \mu u = |u|^{p-1}u - |u|^{q-1}u, \quad u \in H^1(\rn), \label{BL equation in Euclidean space}
\end{equation}
where $1 < p < q$ and $\mu > 0$. For $s \geq 0$, define the function $g(s) = -\mu s + s^p - s^q$ and the corresponding primitive is
\begin{equation*}
    G(s) = - \frac{\mu}{2}s^2  + \frac{s^{p+1}}{p+1} - \frac{s^{q+1}}{q+1}.
\end{equation*}
They proved that the equation \eqref{BL equation in Euclidean space} admits a positive radially symmetric finite-energy solution if $G$ is positive for some $s>0$. Furthermore, this is also necessary, as follows from the Pohozaev identity; see \cite{Lewin_Nodari_CVPDE20}. Consequently, the existence of a positive solution is characterized by 
\begin{equation}
    0 < \mu < \mu^* := \max_{s>0} \lp \frac{2}{p+1} s^{p-1} - \frac{2}{q+1} s^{q-1} \rp = \frac{2 (q+1)^{\frac{p-1}{q-p}} (p-1)^{\frac{p-1}{q-p}} (q-p)}{(p+1)^{\frac{q-1}{q-p}} (q-1)^{\frac{q-1}{q-p}}}. \label{Definition of mu_star}
\end{equation}
Along with the existence results, there have been several studies concerning the uniqueness and qualitative properties of positive solutions. Berestycki, Lions, and Peletier \cite{Berestycki_Lions_Peletier_Indiana81} used an ODE shooting method to prove the existence of positive radial solutions. Recently, Lewin and Nodari \cite{Lewin_Nodari_CVPDE20} studied equation \eqref{BL equation in Euclidean space} and established uniqueness up to Euclidean translations and nondegeneracy of the decaying positive solution when $\mu \in (0, \mu^*)$. 

\medskip

The behavior of the equation shifts dramatically when $\mu \leq 0$ (i.e., $g'(0) \geq 0$). When $\mu < 0$, equation \eqref{BL equation in Euclidean space} does not admit any positive solution in $H^1(\rn) \cap L^{q+1}(\rn)$. The equation for $\mu = 0$ is known as the zero-mass problem:
\begin{equation}
    - \De u = |u|^{p-1}u - |u|^{q-1}u, \quad u \in H^1(\rn). \label{zero-mass equation}
\end{equation}
Unlike the positive-mass problem, the existence of positive solutions to \eqref{zero-mass equation} strongly influenced by the Sobolev critical exponent. For $1<p\leq 2^*-1$, Moroz and Muratov \cite{Moroz_Muratov_JEMS14} established a  Pohozaev identity to preclude the existence of any nontrivial finite energy solutions. Moreover, Wang, Hong, and Li \cite{Wang_Hong_Li_Acta08} used the method of moving spheres to establish that when $1<p<2^*-1$, the only positive solution is $u \equiv 1$, i.e., no decaying positive solution exists. However, entering the supercritical regime ($p > 2^*-1$), a unique radial ground state solution does exist (see \cite{Berestycki_Lions_ARMA1} for existence and \cite{Kwong_McLeod_Peletier_JDE92} for uniqueness). For $p>2^*-1$, Liu \cite{Liu_DCDS17} obtained radial nodal bubble-tower solutions when $p$ is sufficiently close to $2^*-1$. For more results in the Euclidean space, see \cite{Berestycki_Lions_ARMA2, Merle_Peletier_ARMA90, Merle_Peletier_JFA92}.

\medskip

A particularly important case for this equation is cubic-quintic nonlinearity $p =3, \, q=5$. It appears in many applications and usually models systems with
attractive two-body interactions and repulsive three-body interactions; see the references in \cite{Lewin_Nodari_CVPDE20}. Killip, Oh, Pocovnicu, and Vi\c{s}an \cite{KOPV_ARMA_2017} studied the stationary solutions of the cubic–quintic nonlinear Schr\"odinger equation. The corresponding elliptic equation
\begin{equation*}
    - \De u + \mu u = |u|^2u - |u|^4u, \quad u \in H^1(\R^3)
\end{equation*}
admits positive ground state solutions for $0 < \mu < \frac{3}{16}$. They further studied the nondegeneracy of these ground states. This example provides a useful comparison for our hyperbolic problem, where we shall obtain a completely different nonexistence result for the same competing nonlinearity.

\medskip

This specific type of competing nonlinearity has also been generalized to nonlocal and geometric settings. For the fractional Laplacian, \cite{Bhakta_Ganguly_Montoro_AMPA23} considered the analogue:
\begin{equation*}
(-\Delta)^s u - \theta \frac{u}{|x|^{2s}} = u^p - u^q \quad \text{in } \mathbb{R}^N, \quad 0 < u \in \dot{H}^s(\mathbb{R}^N) \cap L^{q+1}(\mathbb{R}^N),
\end{equation*}
where $s \in (0,1)$ and $\dot{H}^s(\mathbb{R}^N)$ is the homogeneous fractional Sobolev space. Let $\Lambda_{N,s} > 0$ denote the best constant in the fractional Hardy inequality. For $\theta \in (0, \Lambda_{N,s})$, this equation admits a solution when $q > p > 2_s^*-1$, but no solution exists if $q > p = 2_s^*-1$. Similar analogous results as in the nonlocal context hold when $\theta = 0$ \cite{Bhakta_Mukherjee_CPAA17}.

\medskip

For the same nonlinearity on complete Riemannian manifolds, Wang and Zhang \cite{wang2023gradient} studied positive solutions of $- \De_g u = u^p - u^q$ on $(M,g)$. They obtained Cheng-Yau-type gradient estimates. As an application, they proved a Liouville theorem on non-compact complete manifolds with nonnegative Ricci curvature: when $1<p<q$ and either $p$ or $q$ lies in $\lp 1, \frac{N+3}{N-1} \rp$, the only positive solution is $u \equiv 1$. For a related Liouville-type result for quasilinear equation, see \cite{He_Ma_Wang_JDE25}. This result demonstrates that curvature assumptions can impose strong restrictions on positive solutions for this kind of equation. However, hyperbolic space has negative Ricci curvature, and the problem considered here also involves the spectral parameter $\la$, so a different analysis is required.

\medskip

A fundamental feature of hyperbolic space $\mathbb{B}^N$, in contrast to Euclidean space, is the presence of a strictly positive spectral gap. Specifically, the $L^2$-bottom of the spectrum of the Laplace–Beltrami operator $-\Delta_{\mathbb{B}^N}$ is given by

\begin{equation}\label{Definition of lambda_1}
\lambda_1 = \lambda_1(\mathbb{B}^N) := \inf_{u \in C_c^{\infty}(\mathbb{B}^N) \setminus {0}} \frac{\int_{\mathbb{B}^N} |\nabla_{\mathbb{B}^N} u|^2 \, dV_{\mathbb{B}^N}}{\int_{\mathbb{B}^N} |u|^2 \, dV_{\mathbb{B}^N}} = \frac{(N-1)^2}{4}.
\end{equation}
Thus, for $\la < \la_1$, the quadratic form associated with $- \De_{\bn} - \la$ is positive definite. The significance of this spectral threshold is already evident for the equation with single-power nonlinearity:
\begin{equation}
    - \De_{\bn} u - \la u = |u|^{p-1}u, \quad u \in H^1(\bn),
\end{equation}
where $N \geq 3, \, p>1$. Mancini and Sandeep \cite{Mancini_Sandeep_08_Pisa} established sharp existence, nonexistence, and uniqueness results for positive solutions for this equation. In particular, when $p<2^*-1$, a positive solution exists precisely when $\la < \la_1$. When $N \geq 4$ and $p = 2^*-1$, the positive solution exists iff. $\la \in \lp \frac{N(N-2)}{4}, \la_1 \rp$; the lower threshold is due to a Pohozaev identity.

\medskip

For our equation \eqref{(1)}, an additional difficulty arises from the interaction between the focusing and defocusing terms. Observe that for $\la > 0$, the primitive $G_{\bn}(s) := \frac{\la}{2}s^2 + \frac{s^{p+1}}{p+1} - \frac{s^{q+1}}{q+1}$ is positive for all sufficiently small $s>0$. But, we shall see that positive solutions may fail to exist for such values of $\la$. Thus positivity of the primitive, which determines the existence range in the positive-mass Euclidean problem, is insufficient in the present setting. We introduce a variational threshold that governs the nonexistence results below the spectral threshold $\la_1$. The energy functional associated with \eqref{(1)} is the functional $J:X\to\R$ given by
\begin{align*}
	J(u) = \f{1}{2} \int_{\bn} \abs{\nabla_{\bn} u}^2 \dv - \f{\la}{2} \int_{\bn} u^2 \dv - \f{1}{p+1} \int_{\bn} |u|^{p+1} \dv + \f{1}{q+1} \int_{\bn} |u|^{q+1} \dv.
\end{align*}
We define
\begin{align}\label{Definition of Lambda}
\La = \La(N,p,q) :=\inf_{u\in X\setminus\{0\}}\f{\displaystyle\int_{\bn}|\nabla_{\bn}u|^2\dv-\f2{p+1}\int_{\bn}|u|^{p+1}\dv+\f2{q+1}\int_{\bn}|u|^{q+1}\dv}{\displaystyle\int_{\bn}u^2\dv}.
\end{align}
By the definition of $\La$, we have
\begin{align*}
    J(u) \geq \frac{\La - \la}{2} \displaystyle\int_{\bn}u^2\dv, \quad u \in X.
\end{align*}
Thus, $J$ is nonnegative on $X$ if $\la \leq \La$. We further establish that $\La \leq \la_1$. Our main result shows that $\La$ determines the exact existence range for positive energy solutions.

\begin{theorem}\label{Main theorem}
Let $N\geq3$ and $1<p<q$. Then the following hold.
\begin{enumerate}
\item[(a)] If $\La<\la<\la_1$, equation \eqref{(1)} admits a positive energy solution.
\item[(b)] If $\la\leq\La$ or $\la \geq \la_1$, equation \eqref{(1)} admits no positive energy solution.
\end{enumerate}
Moreover, every positive energy solution is radially symmetric and strictly radially decreasing about some point of $\bn$.
\end{theorem}

\medskip

We note that, the interval $( \La, \la_1)$ can be empty. We investigate this and show that, for each fixed $N \geq 3$ and $q>1$, there exists $p_0 \in (1,q)$ such that
\begin{equation*}
    \La(N,p,q) < \la_1 \quad \text{for} \; 1<p<p_0. 
\end{equation*}
In contrast, for the cubic-quintic nonlinearity, we prove that
\begin{equation*}
    \La(N,3,5) = \la_1, \quad N \geq 3.
\end{equation*}
Consequently, the equation
\begin{equation*}
    - \De_{\bn}u - \la u = |u|^2u - |u|^4u
\end{equation*}
admits no positive energy solution for any $\la \in \R$. This gives a striking contrast with the Euclidean problem, for which positive ground-state solutions exist when $0 < \mu < \frac{3}{16}$. Thus, the geometry introduces an obstruction beyond the difference in the bottom of the spectra. Although $\La$ provides an exact variational characterization for every fixed $N,p,q$, the characterization of all exponent pairs satisfying $\La < \la_1$ remains open.

\medskip

We now briefly describe the main ideas of the proofs. The nonexistence result for $\la \leq \La$ is obtained through a deformation argument in the upper half-space model of hyperbolic space. Assuming that a positive energy solution exists, we use a Pohozaev-type identity and construct a suitable deformation of the solution that has negative energy. This contradicts the definition of $\La$.

\medskip

For $\La < \la < \la_1$, we first use the existence of a function with negative energy to obtain a positive radial solution of a Dirichlet problem on a sufficiently large geodesic ball. This is achieved through a mountain pass theorem applied to a suitable truncation of the nonlinearity, allowing us to treat arbitrary $1<p<q$. We then adapt the shooting method of Berestycki, Lions, and Peletier \cite{Berestycki_Lions_Peletier_Indiana81} to the associated ODE for \eqref{(1)}
\begin{equation*}
    u''(r) + (N-1) \coth{r} u'(r) + \la u(r) + u(r)^p - u(r)^q = 0.
\end{equation*}
The main difficulty is to ensure that the solution obtained by the shooting method has finite energy, since convergence to zero at infinity alone is insufficient due to the exponential growth of the hyperbolic volume element. We overcome this difficulty by deriving suitable estimates for $-\frac{u'}{u}$, which allow us to distinguish the admissible decay behavior and obtain a positive energy solution. The radial symmetry of positive energy solutions is established by adapting the moving-plane method of Almeida, Damascelli, and Ge \cite{Almeida_Damascelli_Ge_AIHP02}.

\medskip

For the nonexistence result for $\la \geq \la_1$, we use a comparison argument to yield a lower bound on the decay of a positive solution, in the spirit of Ghosh, Joseph, and Karmakar \cite{Ghosh_Joseph_Karmakar_JDE25}. This decay is incompatible with its square integrability.

\section{Geometric and Functional Setting} 

In this section, we recall the geometric and functional framework needed for our analysis. We shall use both the Poincar\'e ball model and the upper half-space model of hyperbolic space. These models are isometric, so the equation \eqref{(1)} can be studied in either representation.

\subsection{The Poincar\'e ball model}

$\bn$ will denote the Poincar\'{e} ball model of the hyperbolic $N$-space, defined by the Euclidean ball
$B(0,1) = \{ x \in \rn : |x| < 1 \}$ equipped with the Riemannian metric $g_{\bn}$ such that $g_{\bn} = \lp \frac{2}{1 - |x|^2} \rp^{2} dx^2$, where $ dx^2$ is the Euclidean metric. The volume element is given by $\dv = \lp \frac{2}{1 - |x|^2} \rp^{N} dx$, where $ dx$ is the Lebesgue measure on $\rn$. For simplicity of notation, we denote by $\langle \cdot, \cdot \rangle$ the inner product on each tangent space.
	
	\medskip

The gradient vector field and the Laplace-Beltrami operator on $\bn$ can be expressed as follows:
\begin{align*}
	\nabla_{\bn} =  \lp \f{1-\abs{x}^2}{2} \rp ^2 \nabla, \ \ 
	\De_{\bn} =  \lp \f{1-\abs{x}^2}{2} \rp ^2 \De + (N-2)  \lp \f{1-\abs{x}^2}{2} \rp  x \cdot \nabla,
\end{align*}
where $\nabla$ denotes the Euclidean gradient vector field and $\De$ is the Euclidean Laplacian. The classical Sobolev space is defined by
\begin{align*}
	H^1(\bn) & := \{u \in L^2 (\bn) \;:\; \int_{\bn} \abs{\nabla_{\bn} u}^2 \mathrm{~d} V_{\bn} < \infty\},
\end{align*}
with the norm 
\begin{align*}
	\norm{u}_{H^1(\bn)} & :=  \lb \int_{\bn}  \lb u^2+\abs{\nabla_{\bn} u}^2 \rb  \mathrm{~d} V_{\bn} \rb ^{\f{1}{2}}.
\end{align*}
From the definition of $\la_1$, \eqref{Definition of lambda_1}, we have that for any $\la < \f{(N-1)^2}{4}$,
\begin{align*}
	\norm{u}_\la :=  \lb \int_{\bn}  \lb \abs{\nabla_{\bn} u}^2 - \la u^2 \rb  \mathrm{~d} V_{\bn} \rb ^{\f{1}{2}}
\end{align*}
is an equivalent norm on $H^1 \lp \bn \rp $. The Poincar\'e-Sobolev inequality \cite{Mancini_Sandeep_08_Pisa} asserts that for $N \geq 3$, $\la \leq \frac{(N-1)^2}{4}$, and $p \in \left(1, \frac{N+2}{N-2} \right]$, there exists an optimal constant $S_{\la,p} > 0$ such that the following holds:
\begin{equation}
	S_{\la,p} \left( \int_{\bn} |u|^{p + 1} \mathrm{~d} V_{\bn} \right)^{\frac{2}{p + 1}} \leq \int_{\bn} \left[|\nabla_{\bn} u|^{2}
	- \la u^{2}\right] \mathrm{~d} V_{\bn}, \label{Poincare-Sobolev}
\end{equation}
for every $u \in H^1 \lp \bn \rp $.\\

The Riemannian distance associated with the metric can be computed explicitly; for $x,y \in \bn$, it is given by
\begin{align}
	d_{\bn}(x,y) & := \cosh^{-1}  \lp  1 + \f{2|x-y|^2}{ \lp 1-|x|^2 \rp  \lp 1-|y|^2 \rp } \rp , \label{hyperbolic metric}
\end{align}
and we will denote $\rho(x) := d_{\bn}(0,x)$. The geodesic ball and geodesic sphere in $\bn$ with center $x \in \bn$ and radius $r > 0$ are defined respectively by
\begin{align*}
B(x,r) := \{ y \in \bn : d_{\bn}(x,y) < r\}, \ \ 
S(x,r) := \{ y \in \bn : d_{\bn}(x,y) = r\}.
\end{align*}
If $x =0$, then the notations for geodesic ball and sphere are $B_r$ and $S_r$ respectively. 

\subsection{The upper half-space model}

Another representation of hyperbolic $N$-space is the upper half-space model $\hn = \R_+^N = \{ x = (y,z) : y \in \R^{N-1}, z \in (0,\infty) \}$ equipped with the metric $g_{\hn} = \f{1}{z^2} dx^2$. Its volume form is $\mathrm{d}V_{\hn} = z^{-N} dx$ and the gradient, Laplace-Beltrami operator are given by
\begin{align*}
	\grad_{\hn} = z^2 \grad \; \; \text{and} \;\; \De_{\hn} = z^2 \De - (N-2) z \f{\partial}{\partial z}
\end{align*} 
The Poincar\'e ball model and upper half-space models are isometric. The isometry $M : \bn \to \hn$ is given by 
\begin{align}
	M \lp x \rp  = M \lp (y, z) \rp = \lp \f{2y}{\abs{y}^2 + \lp 1 + z \rp ^2}, \f{1-\abs{x}^2}{\abs{y}^2 + \lp 1 + z \rp ^2}  \rp , \label{Isometry between two models}
\end{align}
with the property $M = M^{-1}$. In particular, $M^* g_{\hn} = g_{\bn}$. Consequently, if $u$ solves \eqref{(1)} in $\bn$, then $u \circ M^{-1}$ solves
\begin{equation} \label{Equation on the upper half-space model}
    - \De_{\hn}u - \la u = |u|^{p-1}u - |u|^{q-1}u \quad \text{in} \; \hn.
\end{equation}
Since the isometry preserves the volume element and Dirichlet energy, it also preserves the corresponding Sobolev and Lebesgue norms.

\subsection{Conformal change of metric}\label{Conformal transformation on upper half-space} 
For a conformal diffeomorphism $f: (M_1, g_1) \to (M_2, g_2)$ with $f^*g_2 = \phi^{\frac{4}{N-2}}g_1$, the Conformal Laplacian $L_g := -\Delta_g + \frac{N-2}{4(N-1)}S_g$ ($S_g$ is the scalar curvature) satisfies the covariance property:
\begin{align*}
L_{g_1}(\phi(v \circ f)) = \phi^{\frac{N+2}{N-2}} (L_{g_2} v) \circ f.
\end{align*}
In particular, if $v$ solves $L_{g_2}v = |v|^{2^*-2}v$ on $M_2$, then $u = \phi(v \circ f)$ solves $L_{g_1}u = |u|^{2^*-2}u$ on $M_1$ and preserves the $L^{2^*}$ norm: $\|u\|_{L^{2^*}(M_1)} = \|v\|_{L^{2^*}(M_2)}$.

\medskip

We take the conformal transformation for the upper half-space model. When applied to the hyperbolic metric $g_{\hn}$ it relates to the Euclidean metric $g_e$ on $\rn_+$ via the factor $\phi = h^{\frac{N-2}{2}}$, where $h(x) = \frac{1}{z}$. The equation \eqref{(1)} on the hyperbolic space is equivalent to the Euclidean Dirichlet problem on $\rn_+$ for $v(y,z) = \phi u(y,z) = z^{- \frac{N-2}{2}} u(y,z)$:
\begin{align}
- \Delta v - \tilde{\lambda} h^2 v = h^\alpha |v|^{p-1}v - h^\beta |v|^{q-1}v, \quad  \text{in} \; \rn_+, \label{Conformal equation on the upper half-space}
\end{align}
where the parameters are related as follows:
\begin{align*}
\tilde{\lambda} = \lambda - \frac{N(N-2)}{4}, \ \ \alpha = N - (p+1) \frac{N-2}{2} \ \  \mbox{and}  \ \ \beta = N - (q+1) \frac{N-2}{2}.
\end{align*}
The conformal transformation also relates the corresponding energy integrals. For $u \in C_c^\infty(\hn)$, we have
\begin{align*}
    & \int_{\hn} \lp |\nabla_{\hn}u|^2 - \la u^2 \rp \dvh = \int_{\rn_+} \lp | \nabla v|^2 - \tilde{\la} \frac{v^2}{z^2} \rp dx, \\
    \text{and} & \int_{\hn} |u|^{p+1} \dvh = \int_{\rn_+} \frac{|v|^{p+1}}{z^\al} dx, \; \int_{\hn} |u|^{q+1} \dvh = \int_{\rn_+} \frac{|v|^{q+1}}{z^\beta} dx.
\end{align*}
The corresponding energy space is
\begin{align*}
    \bar X = D_0^{1,2}(\rn_+)\cap L^{q+1}(\rn_+,z^{-\beta}dx).
\end{align*}

Here, $L^{q+1}(\rn_+,z^{-\beta}dx)$ denotes the weighted Lebesgue space of measurable functions $v$ such that
\begin{align*}
    \int_{\rn_+}\f{\abs{v}^{q+1}}{z^\beta}dx<\infty,
\end{align*}
equipped with the norm
\begin{align*}
    \norm{v}_{L^{q+1}(\rn_+,z^{-\beta}dx)} := \lp\int_{\rn_+}\f{\abs{v}^{q+1}}{z^\beta}dx\rp^{\f{1}{q+1}}.
\end{align*}
The conformal change identifies $X$ with $\bar X$. Here, the Hardy inequality ensures that
\begin{align*}
    \int_{\rn_+}\f{v^2}{z^2}dx \leq 4\int_{\rn_+}\abs{\nabla v}^2dx,
\end{align*}
and the weighted $L^{p+1}$ integrability follows from the same interpolation used above. The energy functional associated with the transformed equation \eqref{Conformal equation on the upper half-space} is $I:\bar X\to\R$ such that
\begin{align*}
    J(u)=I(v) &= \f12\int_{\rn_+}\abs{\nabla v}^2dx - \f{\tilde{\la}}2\int_{\rn_+}\f{v^2}{z^2}dx - \f{1}{p+1}\int_{\rn_+}\f{\abs{v}^{p+1}}{z^\al}dx + \f{1}{q+1}\int_{\rn_+}\f{\abs{v}^{q+1}}{z^\beta}dx.
\end{align*}
This formulation will be used in the proof of nonexistence for $\la \leq \La$, where the upper half-space coordinates allow us to construct suitable deformations of the energy.

\section{Radial symmetry via moving plane method}\label{sec3}

In this section, we establish the radial symmetry of positive energy solutions to \eqref{(1)}. The proof follows from the moving plane method developed by Almeida, Damascelli, and Ge \cite{Almeida_Damascelli_Ge_AIHP02}, using the decay of solutions at infinity. Our argument applies to all $1<p<q$, without imposing any restriction relative to the Sobolev critical exponent.

\begin{theorem} \label{Positive solutions are radial}
	Let $N \geq 3, \la < \la_1,\; \text{and} \, 1<p<q<\infty$. Then any positive energy solution to \eqref{(1)} is radially symmetric and strictly radially decreasing about some point of $\bn$.
\end{theorem}

    \begin{proof}
    Let $u \in H^1(\bn) \cap L^{q+1}(\bn)$ be a positive solution to \eqref{(1)}. We observe that $u$ is bounded. Indeed, since $q>p$, there exists $M>0$ such that $\la s + s^p - s^q \leq 0$, for every $s \geq M$. Testing the equation \eqref{(1)} by $(u-M)^+$, we get
    \begin{align*}
        \int_{\bn} \abs{\nabla_{\bn} (u-M)^+}^2 \dv \leq 0.
    \end{align*}
    This implies $u \leq M$. By elliptic regularity we have $u \in C^2(\bn)$. Furthermore, $u$ satisfies
    \begin{align*}
        - \De_{\bn} u = (\la + u^{p-1} - u^{q-1})u \quad \text{in} \, \bn.
    \end{align*}
    Note that the coefficient $\la + u^{p-1} - u^{q-1}$ is bounded. Therefore by applying standard local elliptic estimates, together with $u \in L^2(\bn)$, we have
    \begin{align}
        u(x) \to 0 \quad \text{as} \; d_{\bn}(0,x) \to \infty. \label{u goes to zero near infinity}
    \end{align}
    
	Let $A_t$ be a one-parameter group of isometries which is $C^1 \lp \R \times \bn, \bn \rp $ and $I$ be a reflection through a hypersurface $U \subset \bn$ such that $A_t I A_t = I, \;\; \forall t \in \R$. Let $X$ be the corresponding vector field, defined as
	\begin{align*}
		X(y) = \f{\partial A_t(y)}{\partial t} \vert_{t=0},\quad \text{for} \; y \in \bn.
	\end{align*}
	
	Let us define a one-parameter family of reflections by
	\begin{align*}
		I_t = A_t I A_{-t}.
	\end{align*} 
	Let $U_t$ be the hypersurfaces of $\bn$ fixed by $I_t$. For the existence of such reflections, see \cite{Almeida_Damascelli_Ge_AIHP02}. Furthermore, the hypersurfaces $U_t, t \in \R$ form a foliation for $\bn$ and are pairwise disjoint. For $t \in \R$, we define
	\begin{align*}
		Q_t = \bigcup\limits_{- \infty < s < t} U_s, \quad \text{and} \quad Q^t = \bigcup\limits_{t<s<+\infty} U_s.
	\end{align*}
	Then for every $t \in \R$, we have $I_t(Q_t) \subset Q^t$, and $I_t(Q^t) \subset Q_t$.

    \medskip
	
	For $t \in \R$ and $x \in Q_t$ we define
	\begin{align*}
		x_t & := I_t(x),\\
		u_t(x) & := u(x_t) = u \lp I_t(x) \rp 
	\end{align*}
	Now set $\mathcal{T} := \{t \in \R \; : \; \forall \tau > t, \; u \geq u_{\tau} \; \text{in} \; Q_\tau \}$.

    \medskip
	
	To get directional symmetry, we proceed as in the moving plane method in $\rn$. We prove this in three steps:\\
	\textbf{Step I:} $\mathcal{T}$ is nonempty.\\
	\textbf{Step II:} $\mathcal{T}$ is bounded below.\\
	\textbf{Step III:} Let $\overline{\al} := \inf \mathcal{T}$. Then $u \equiv u_{\overline{\al}}$ in $Q_{\overline{\al}}$.

    \medskip
	
	Firstly, we observe that since $u \in H^1 \lp \bn \rp $, for any $\al \in \R$, $(u_\al - u)^+ \in H^1 \lp \bn \rp $. Now, using $(u_\al - u)^+$ as a test function for \eqref{(1)}, we have
	\begin{align}
		& \int_{Q_\al}  \lp   \abs{\nabla_{\bn} (u_\al - u)^+}^2 - \la \lb (u_\al - u)^+ \rb^2 \rp  \dv \notag \\
		& \hspace*{2cm} = \int_{Q_\al}  \lb (u_\al^p - u^p) - (u_\al^q - u^q) \rb (u_\al - u)^+ \dv. \label{Test with positive part}
	\end{align}
	Observe that, due to the test function, the domain of integration is $Q_\al \cap \{u_\al > u\}$. In this domain, we have $u_\al^q \geq u^q$. This implies
	\begin{align}
		\int_{Q_\al}  \lb (u_\al^p - u^p) - (u_\al^q - u^q) \rb (u_\al - u)^+ \dv & \leq \int_{Q_\al} (u_\al^p - u^p)(u_\al - u)^+ \dv \notag \\
        & \leq p \int_{Q_\al} u_\al^{p-1} \lb (u_\al - u)^+ \rb ^2 \dv. \label{3.3}
	\end{align}
    From \eqref{u goes to zero near infinity}, we argue that for every $\delta > 0$, there exists a sufficiently large geodesic ball $B_R$ such that $u(x) < \delta$, for every $x \in \bn \setminus B_R$.

    \medskip

    Now, we can choose $\al_1$ large enough such that $Q^{\al_1}$ lies outside $B_R$. Then for $x \in Q_{\al_1}$, we have $I_{\al_1}(x) \in Q^{\al_1}$, i.e., $u_{\al_1}(x) < \delta$, for all $x \in Q_{\al_1}$. On the other hand, from the Poincar\'e inequality, we have
    \begin{align}
        \int_{Q_{\al_1}} \lp \abs{\nabla_{\bn} (u_{\al_1} - u)^+}^2 - \la \lb (u_{\al_1} - u)^+ \rb^2 \rp \dv \geq (\la_1 - \la) \int_{Q_{\al_1}} \lb (u_{\al_1} - u)^+ \rb^2 \dv. \label{3.4}
    \end{align}
    Now combining \eqref{Test with positive part}, \eqref{3.3}, and \eqref{3.4}, we obtain
    \begin{align*}
        (\la_1 - \la) \int_{Q_{\al_1}} \lb (u_{\al_1} - u)^+ \rb^2 \dv \leq p \delta^{p-1} \int_{Q_{\al_1}} \lb (u_{\al_1} - u)^+ \rb^2 \dv.
    \end{align*}
    We choose $\delta >0$ sufficiently small such that $p \delta^{p-1} < \la_1 - \la$. Then, using the properties of foliations we argue that for every $\al > \al_1$, we have $(u_\al - u)^+ \equiv 0$ on $Q_\al$. This implies $(\al_1, + \infty) \subset \mathcal{T}$. This completes the \textbf{Step I}.

    \medskip 
	
	From \eqref{u goes to zero near infinity}, we know that $u(x) \to 0$ as $d_{\bn}(0,x) \to \infty$. This implies
	\begin{align*}
		\lim\limits_{\al \to - \infty} \sup_{Q_\al} u = 0.
	\end{align*}
	Therefore, there must be $\al_1 > - \infty$ such that $ \lp - \infty, \al_1 \rp  \cap \mathcal{T} = \emptyset$. This completes the proof of\\
    \textbf{Step II}.

    \medskip
	
	  Let $\overline{\al} = \inf \mathcal{T}$. By continuity of the foliation and of $u$, we have $u \geq u_{\overline{\al}}$ in $Q_{\overline{\al}}$. Now, in $Q_{\overline{\al}}$
	\begin{align}
		- \De_{\bn}  \lp u - u_{\overline{\al}} \rp  & = \la  \lp u - u_{\overline{\al}} \rp  +  \lb   \lp u^p - u^q \rp  -  \lp u_{\overline{\al}}^p - u_{\overline{\al}}^q \rp  \rb.  \label{2.2}
	\end{align}
	Now for a fixed $x \in Q_{\overline{\al}}$, we have
	\begin{align*}
		 \lb   \lp u^p - u^q \rp  -  \lp u_{\overline{\al}}^p - u_{\overline{\al}}^q \rp  \rb (x) & =  \lp pC_x^{p-1} - q C_x^{q-1} \rp   \lp u - u_{\overline{\al}} \rp (x), \quad \text{where} \; u_{\overline{\al}}(x) \leq C_x \leq u(x).\\
		& \geq - q \norm{u}_{L^\infty \lp \bn \rp }^{q-1}  \lp u - u_{\overline{\al}} \rp (x).
	\end{align*}
	Therefore \eqref{2.2} becomes
	\begin{align*}
		- \De_{\bn}  \lp u - u_{\overline{\al}} \rp + \lp \abs{\la} + q \norm{u}_{L^\infty \lp \bn \rp }^{q-1} \rp \lp u - u_{\overline{\al}} \rp  \geq 0.
	\end{align*}
	Since $Q_{\overline{\al}}$ is connected, from the strong maximum principle, we have either $ u \equiv u_{\overline{\al}}$ or $u > u_{\overline{\al}}$ in $Q_{\overline{\al}}$. Suppose $u > u_{\overline{\al}}$ in $Q_{\overline{\al}}$. Then, by Hopf's lemma, we have $X (u)(x) < 0$, for $x \in U_{\overline{\al}}$. 

    \medskip
	
	Choose $x_0 \in U_{\overline{\al}}$ and $ R >0$ sufficiently large such that $u(x) < \delta$, for $x \in \bn \setminus B(x_0,R)$, where $p \delta^{p-1} < \la_1 - \la$. Now, from the continuation of foliation there exists $\eta_0 >0$ such that
    \begin{align}
	    I_{\overline{\al} -\eta}  \lp B(x_0,R) \rp  \subset B(x_0, 2R), \; \forall \; 0 < \eta < \eta_0. \label{Reflection relationship}
	\end{align}
    By the definition of $\overline{\al}$, we construct an increasing sequence $\al_n \nearrow \overline{\al}$ such that $\al_n > \overline{\al} - \eta_0$ and there exist points $y_n \in Q_{\al_n}$ such that $u(y_n) < u_{\al_n}(y_n)$. 

    \medskip

    We claim that $y_n$ can be chosen in $B(x_0,2R)$. Indeed, suppose that for some $n$, $u \geq u_{\al_n}$ in $Q_{\al_n} \cap B(x_0, 2R)$. Then $(u_{\al_n} - u)^+ = 0$ in $Q_{\al_n} \cap B(x_0, 2R)$. Moreover, from \eqref{Reflection relationship}, we have $u_{\al_n}(x) < \delta$ for $x \in Q_{\al_n} \setminus B(x_0, 2R)$. As in \textbf{Step I}, testing with $ \lp u_{\al_n} - u \rp ^+$ and using the Poincar\'e inequality, we will have $(u_{\al_n} - u)^+ = 0$ in $Q_{\al_n}$, which is a contradiction.

    \medskip

    Now, modulo a subsequence $y_n \to y \in \overline{Q_{\overline{\al}}}$. By continuity, we have $u(y) \leq u_{\overline{\al}}(y)$. Since $u > u_{\overline{\al}}$ in $Q_{\overline{\al}}$, we must have $y \in U_{\overline{\al}}$. Consequently, we will have $X(u)(y) \geq 0$, which contradicts $X(u)(y) < 0$ on $U_{\overline{\al}}$. Therefore, $u \equiv u_{\overline{\al}}$ in $Q_{\overline{\al}}$. This completes \textbf{Step III}.

    \medskip
	
	We consider $N$ orthogonal directions in $\bn$ and obtain the symmetry along these directions using the above three steps. Then, combining these $N$ orthogonal directional symmetries, we get full radial symmetry around some point $x_0 \in \bn$. But as the equation \eqref{(1)} is invariant under the hyperbolic translations, without loss of generality, we can state that $u$ is symmetric around the origin.
\end{proof}
For the detailed proofs of this kind of result on real hyperbolic space, we suggest \cite{Almeida_Damascelli_Ge_AIHP02}.

\medskip

\section{Nonexistence results}

In this section, we establish two nonexistence results for positive energy solutions of \eqref{(1)}. First nonexistence result is when $\la$ is above the bottom of the spectrum, i.e., $\la \geq \la_1$ and the second one is when $\la \leq \La$.

\subsection{Nonexistence result at or above the spectral threshold}

The following identity, known as Picone's inequality, will be used in this context: 
	Let $u,v \in H_{loc}^1 \lp \bn \rp $ be two positive functions. Then
	\begin{align}
		\mathcal{B}(u,v) & := \< \nabla_{\bn} u , \nabla_{\bn}  \lp u - \f{v^2}{u^2}u \rp  \> + \< \nabla_{\bn} v, \nabla_{\bn}  \lp v - \f{u^2}{v^2}v \rp  \> \notag \\
		& \geq C \min\{u^2, v^2\} \abs{\nabla_{\bn}  \lp \log u - \log v \rp }^2. \label{Picone Inequality}
	\end{align}

\medskip

We now establish a nonexistence result for $\la \geq \la_1$. The argument is based on a comparison method. By observing the fact $u^{p-1} - u^{q-1} >0$ for small $u$, one may speculate that if a positive energy solution exists, then it must decay no faster than $\sinh^{-\frac{N-1}{2}} d_{\bn}(x,0)$, which is insufficient for square integrability. 

\medskip

One should also note that, since we are above the bottom of the spectrum, the comparison principle does not automatically hold. Therefore, constructing a lower barrier is not sufficient; one must also justify the validity of the comparison principle in this setting. The purpose of the following theorem is precisely to address this issue and provide our first nonexistence result. The argument mimics that of \cite{Dutta_Sandeep_Pisa25, Ghosh_Joseph_Karmakar_JDE25}.

\medskip

We begin by constructing a family of positive radial barriers whose decay approaches the borderline rate for square integrability. The following lemma strengthens \cite[Lemma 5.2]{Ghosh_Joseph_Karmakar_JDE25}. While Ghosh, Joseph, and Karmakar establish this for $\la \geq \la_0 > \la_1$, the following lemma shows that the inequality holds for every $\la \geq \la_1, \, \rho > 0, \, \eps>0$.
\begin{lemma}
    Let $\la \geq \la_1$ and for $\eps > 0$ consider $v_\eps(\rho) := \lp \sinh \f{\rho}{2} \rp ^{-(N-1+\eps)}$. Then $f(\rho, \eps) := - v_\eps'' (\rho) - (N-1) \coth \rho \, v_\eps'(\rho) - \la v_\eps(\rho) < 0$, for all $\rho > 0$.
\end{lemma}

\begin{proof}
    Let $a = N - 1 + \eps$, then $v_\eps(\rho) = \lp \sinh \f{\rho}{2} \rp ^{-a}$. Then we have
    \begin{align*}
        v_\eps'(\rho) & = - \frac{a}{2} \coth{\frac{\rho}{2}} v_\eps(\rho),\\
        v_\eps''(\rho) & = \lp \frac{a}{4} \operatorname{csch}^2\frac{\rho}{2} + \frac{a^2}{4} \coth^2 \frac{\rho}{2} \rp v_\eps(\rho).
    \end{align*}
    These imply
    \begin{align*}
        f(\rho, \eps) = \lp - \frac{a^2}{4} \coth^2 \frac{\rho}{2} - \frac{a}{4} \operatorname{csch}^2\frac{\rho}{2} + \frac{(N-1)a}{2} \coth{\rho} \coth{\frac{\rho}{2}} - \la \rp v_\eps(\rho).
    \end{align*}
    Now, using two straightforward identities of hyperbolic functions $\coth^2 \frac{\rho}{2} = 1 + \frac{1}{\sinh^2 \frac{\rho}{2}}$ and $\coth{\rho} \coth{\frac{\rho}{2}} = 1 + \frac{1}{2 \sinh^2 \frac{\rho}{2}}$, we have
    \begin{align*}
        f(\rho, \eps) & = \lp - \frac{a^2}{4} + \frac{(N-1)a}{2} - \la \rp v_\eps(\rho) + \lp - \frac{a^2}{4} - \frac{a}{4} + \frac{(N-1)a}{4} \rp \frac{v_\eps(\rho)}{\sinh^2 \frac{\rho}{2}}\\
        & = \lp - \frac{a^2}{4} + \frac{(N-1)a}{2} - \la \rp v_\eps(\rho) - a(a-N+2) \frac{v_\eps(\rho)}{4 \sinh^2 \frac{\rho}{2}}\\
        & = \lp \la_1 - \la - \frac{\eps^2}{4} \rp v_\eps(\rho) - (N-1+\eps)(1+\eps) \frac{v_\eps(\rho)}{4 \sinh^2 \frac{\rho}{2}}.
    \end{align*}
    Since $\la \geq \la_1$, we have
    \begin{align*}
        f(\rho, \eps) \leq - \frac{\eps^2}{4} v_\eps(\rho) < 0, \quad \forall \rho > 0, \, \eps>0.
    \end{align*}
\end{proof}

\begin{theorem}
    Let $N \geq 3$ and $1<p<q$. For $\la \geq \la_1$, equation \eqref{(1)} does not admit a positive energy solution.
\end{theorem}

\begin{proof}
    Let $\la \geq \la_1$ and let $u \in H^1(\bn) \cap L^{q+1}(\bn)$ be a positive solution to \eqref{(1)}. We fix $\ga \in (0,1)$. Since $1<p<q$, we have
    \begin{align*}
        \la + u^{p-1} - u^{q-1} > \la_1, \;\;\; \text{whenever}\; 0< u \leq \ga.
    \end{align*}
    Therefore $u$ solves
    \begin{align}
		- \De_{\bn}u - \la_1 u > 0 \quad \text{on} \{u \leq \ga\}. \label{u is a supersolution}
	\end{align}
    For $\eps > 0$, consider $v_\eps(\rho) := \lp \sinh \f{\rho}{2} \rp ^{-(N-1+\eps)}$, where $\rho = d_{\bn}(0,x)$. Then from the previous lemma we have
    \begin{align*}
        f(\rho, \eps) = - v_\eps'' (\rho) - (N-1) \coth (\rho) v_\eps'(\rho) - \la v_\eps(\rho) < 0.
    \end{align*}
    We consider $R_0 = 2 \sinh^{-1}  \lp \ga^{- \f{1}{N-1}} \rp$ and define
    \begin{align*}
        \tilde{v}_\eps(x) := \begin{cases}
            v_\eps(R_0), \quad & \text{if} \; \rho(x) \leq R_0,\\
            v_\eps (\rho(x)), & \text{if} \; \rho(x) > R_0.
        \end{cases}
    \end{align*}
    Then $\tilde{v}_\eps \in H^1(\bn)$ is a decreasing family in $\eps$ and $0< \tilde{v}_\eps \leq \ga$. Now we choose a positive constant $C_0 \in (0,1)$, independent of $\eps$ such that $C_0 \ga < \min_{\overline{B_{R_0}}} u$. Thus $C_0 \tilde{v}_\eps \leq u$ on $\overline{B_{R_0}}$. Setting $w_\eps := C_0 \tilde{v}_\eps$, we have
    \begin{align}
		- \De_{\bn} w_\eps - \la_1 w_\eps \leq 0 \quad \text{in} \; \bn \setminus \overline{B_{R_0}}. \label{w_eps is a subsolution}
	\end{align}
    Now we choose a cutoff function $\eta \equiv 1$ in $B_R$ and $\eta \equiv 0$ in $B_{R+1}^c$, where $R > R_0$. Next we multiply \eqref{w_eps is a subsolution} by $\phi_1 = \eta w_\eps^{-1}  \lp w_\eps^2 - u^2 \rp ^+$ and \eqref{u is a supersolution} by $\phi_2 = \eta u^{-1}  \lp w_\eps^2 - u^2 \rp ^+$ and subtracting we get
	\begin{align*}
		\int_{\{w_\eps \geq u\}} \eta \mathcal{B}  \lp w_\eps, u \rp  \dv \leq I_R + II_R,
	\end{align*}
	where
	\begin{align*}
		\mathcal{B}(w_\eps,u) & := \< \nabla_{\bn} w_\eps , \nabla_{\bn}  \lp w_\eps - \f{u^2}{w_\eps^2}w_\eps \rp  \> + \< \nabla_{\bn} u, \nabla_{\bn}  \lp u - \f{w_\eps^2}{u^2}u \rp  \>,\\
		I_R & = \int_{B_{R+1} \setminus B_R} \abs{\nabla_{\bn} \eta}  \lp \abs{\nabla_{\bn}u} u^{-1}  \lp w_\eps^2-u^2 \rp ^+ \rp  \dv,\\
		II_R & = \int_{B_{R+1} \setminus B_R} \abs{\nabla_{\bn} \eta}  \lp \abs{\nabla_{\bn} \log w_\eps}  \lp w_\eps^2 - u^2 \rp ^+ \rp  \dv.
	\end{align*}
	Using the Picone's inequality and passing the limit $R \to \infty$, in \cite{Ghosh_Joseph_Karmakar_JDE25} it has been proven that
	\begin{align*}
		\int_{\{w_\eps \geq u\}} u^2 \abs{\nabla_{\bn} \lp \log w_\eps - \log u \rp }^2 \dv \leq 0.
	\end{align*}
	Since $u \neq 0$, we have that $\log w_\eps - \log u = C$ (constant) on $\{w_\eps \geq u\}$. Since $u, w_\eps$ are continuous and on the boundary of $\{w_\eps \geq u\}$ these two functions are equal, we will have $w_\eps = u$ on $\{w_\eps \geq u\}$. Now passing the limit $\eps \to 0$, we will have
	\begin{align*}
		C \sinh  \lp  \f{d_{\bn}(0,x)}{2} \rp ^{-(N-1)} \leq u(x), \quad \forall x \in B_{R_0}^c.
	\end{align*}
	Hence, $u \notin L^2(\bn)$. Therefore \eqref{(1)} does not admit any positive solution when $\la \geq \la_1$.
\end{proof}

\subsection{nonexistence result below the spectral threshold}

First, we obtain a simple nonexistence threshold from the definition of
$\la_1$ and the structure of the nonlinearity. Let
\begin{align*}
    h(t) = t^{p-1} - t^{q-1}, \qquad
    \la_{p,q} := \max_{t \geq 0} h(t) = h(t_{p,q}),
\end{align*}
where
\begin{align*}
    t_{p,q} = \lp \f{p-1}{q-1} \rp^{\f{1}{q-p}}.
\end{align*}

\begin{lemma}
    If $\la \leq \la_1-\la_{p,q}$, then
    \eqref{(1)} does not possess any positive energy solution.
\end{lemma}

\begin{proof}
    If possible, let $U$ be a positive energy solution to
    \eqref{(1)}. Testing the equation by $U$, we obtain
    \begin{align*}
        \int_{\bn} \abs{\nabla_{\bn}U}^2 \dv
        - \la \int_{\bn} U^2 \dv
        = \int_{\bn} h(U)U^2 \dv
        \leq \la_{p,q} \int_{\bn} U^2 \dv.
    \end{align*}
    Since the bottom of the spectrum $\la_1$ is not attained by a
    nonzero function in $H^1(\bn)$, we have
    \begin{align*}
        \la_1 \int_{\bn} U^2 \dv
        < \int_{\bn} \abs{\nabla_{\bn}U}^2 \dv.
    \end{align*}
    Combining the above two inequalities, we get
    \begin{align*}
        (\la_1-\la)\int_{\bn} U^2 \dv
        < \la_{p,q}\int_{\bn} U^2 \dv.
    \end{align*}
    Therefore $\la>\la_1-\la_{p,q}$, which is a contradiction.
\end{proof}

We also note that $\La>\la_1-\la_{p,q}$. To see this, let us define
\begin{align*}
    k(t)=\f{2}{p+1}t^{p-1}-\f{2}{q+1}t^{q-1},\qquad c_{p,q}:=\max_{t\geq0}k(t).
\end{align*}
Since $1<p<q$, the function $k$ is positive for sufficiently small $t>0$ and tends to $-\infty$ as $t\to\infty$. Thus, its positive maximum is attained at some $t_0>0$. For every $t>0$, we have
\begin{align*}
    k(t)=\f{2}{t^2}\int_0^t s h(s)\,ds<\f{2}{t^2}\int_0^t s\la_{p,q}\,ds=\la_{p,q},
\end{align*}
where the inequality is strict because $h(s)<\la_{p,q}$ except at its unique maximum point and $h$ is a continuous function. In particular, $c_{p,q}=k(t_0)<\la_{p,q}$.

\medskip

Now, for every $u\in X\setminus\{0\}$, the definition of $\la_1$ gives
\begin{align*}
    & \int_{\bn}\abs{\nabla_{\bn}u}^2\dv-\f{2}{p+1}\int_{\bn}\abs{u}^{p+1}\dv+\f{2}{q+1}\int_{\bn}\abs{u}^{q+1}\dv\\
     & \hspace{2cm} =\int_{\bn}\abs{\nabla_{\bn}u}^2\dv-\int_{\bn}k(\abs{u})u^2\dv\\
     & \hspace{2cm} \geq(\la_1-c_{p,q})\int_{\bn}u^2\dv.
\end{align*}
Taking the infimum, we obtain
\begin{align*}
    \La\geq\la_1-c_{p,q}>\la_1-\la_{p,q}.
\end{align*}

\begin{remark}\label{Lambda is less or equal to lambda_1}
    Also, it can be shown that $\La \leq \la_1$. Let us denote the quotient in the definition of $\La$ to be
    \begin{align*}
     \mathcal{R}(u) = \f{ \int_{\bn}\abs{\nabla_{\bn}u}^2\dv - \f{2}{p+1}\int_{\bn}\abs{u}^{p+1}\dv + \f{2}{q+1}\int_{\bn}\abs{u}^{q+1}\dv}{\int_{\bn}u^2\dv}.
    \end{align*}
    Fix $\vp\in C_c^\infty(\bn)\setminus\{0\}$. For $t>0$,
\begin{align*}
\mathcal{R}(t\vp) = \f{ \int_{\bn}\abs{\nabla_{\bn} \vp}^2\dv}{\int_{\bn}\vp^2\dv} - \f{2 t^{p-1}}{p+1} \f{\int_{\bn}\abs{\vp}^{p+1}\dv}{\int_{\bn}\vp^2\dv} + \f{2 t^{q-1}}{q+1} \f{\int_{\bn}\abs{\vp}^{q+1}\dv}{\int_{\bn}\vp^2\dv}.
\end{align*}
Since $p,q>1$, letting $t\to0^+$ gives
\begin{align*}
    \La \leq \f{ \int_{\bn}\abs{\nabla_{\bn} \vp}^2\dv}{\int_{\bn}\vp^2\dv}.
\end{align*}
Now taking the infimum over all $\vp \in C_c^\infty(\bn) \setminus \{0\}$ and using the definition of $\la_1$, we have $\La \leq \la_1$.

\end{remark}

\begin{remark}
    We observe that $c_{p,q}$ is equal to $\mu^*$, from \eqref{Definition of mu_star} i.e., $\La \geq \la_1 - \mu^*$: the range of $\la$ for which the positive solution exists to \eqref{(1)}, is always smaller than the existence range for the Euclidean case.
\end{remark}

Now we focus on the main nonexistence theorem. From the definition of $\La$, \eqref{Definition of Lambda}, we observe that
\begin{align*}
    J(u)\geq \f{\La-\la}{2}\int_{\bn}u^2\dv, \qquad \forall u\in X.
\end{align*}
Hence, if $\la\leq\La$, the energy is nonnegative throughout $X$. We will show that the existence of a positive energy solution produces a deformation with negative energy, contradicting this property.

\medskip

We use the upper half-space formulation in \Cref{Conformal transformation on upper half-space} to construct the required deformation. If $u \in X$ is a positive energy solution of \eqref{Equation on the upper half-space model}, then its conformal counterpart $v = z^{- \frac{N-2}{2}} u(y,z)$ solves \eqref{Conformal equation on the upper half-space} and $J(u) = I(v)$, where $x = (y,z) \in \rn_+$. Since we shall rescale $y$ while keeping $z$ fixed, it is convenient to separate the Dirichlet energy into the gradient terms corresponding to $y$ and $z$. Let us denote
\begin{align*}
    G_y &= \int_{\rn_+}\abs{\nabla_y v}^2dx,\qquad G_z = \int_{\rn_+}\abs{v_z}^2dx,\qquad S = \int_{\rn_+}\f{v^2}{z^2}dx,\\
    P &= \int_{\rn_+}\f{\abs{v}^{p+1}}{z^\al}dx,\qquad Q = \int_{\rn_+}\f{\abs{v}^{q+1}}{z^\beta}dx.
\end{align*}
Then, the energy functional is
\begin{align*}
    I(v) = \f12\lp G_y+G_z-\tilde{\la}S\rp - \f{P}{p+1}+\f{Q}{q+1}.
\end{align*}
Under a dilation of $y$-variable, all the terms except $G_y$ scale in the same way. In the proof of the following theorem, we derive a Pohozaev identity. We then use the scaling to construct a function with negative energy contradicting the nonnegativity of $I$ for $\la \leq \La$. The deformation technique is in the spirit of \cite{Jeanjean_Tanaka_PAMS03}.

\begin{theorem}\label{Nonexistence theorem for 1<p<q case}
    Let $N\geq3$ and $1<p<q$. If $\la\leq\La$, then \eqref{(1)} does not admit any positive energy solution.
\end{theorem}

\begin{proof}
    First we observe that if $\la \leq \La$, 
	\begin{align*}
		J(u) \geq 0, \;\; \forall u \in X, \; \text{i.e.,} \; I(v) \geq 0, \;\; \forall v \in \bar{X}.
	\end{align*}
    If possible, let $v$ be a positive solution to \eqref{Conformal equation on the upper half-space}, when $\la \leq \La$. From the weak formulation of \eqref{Conformal equation on the upper half-space}, we get
	\begin{align}
		G_z + G_y - \tilde{\la} S - P + Q = 0. \label{Weak formula}
	\end{align}
	
	Now, we derive a Pohozaev-type identity. Choose a smooth function $\eta:[0,\infty)\to[0,1]$ such that $\eta(s)=1$ for $0\leq s\leq1$ and $\eta(s)=0$ for $s\geq2$. Let $r=\abs{x}=\sqrt{\abs{y}^2+z^2}$. For $R>2$, define
    \begin{align*}
        \psi_R(y,z)=\eta\lp\f rR\rp\lb1-\eta(Rz)\rb.
    \end{align*}
    Then $\psi_R\in C_c^\infty(\rn_+)$ and
    \begin{align*}
        \operatorname{supp}\psi_R\subset \{x\in\rn_+:r\leq2R,\ z\geq\f1R \}.
    \end{align*}
    Moreover, $\psi_R=1$ when $r\leq R$ and $z\geq2/R$, so $\psi_R\to1$ pointwise in $\rn_+$ as $R\to\infty$.

    \medskip

    Now,
    \begin{align*}
        \nabla\psi_R=\f1R\eta'\lp\f rR\rp\lb1-\eta(Rz)\rb\f{x}{r}-R\eta\lp\f rR\rp\eta'(Rz)e_N.
    \end{align*}
	$\eta'  \lp \f{r}{R} \rp $ is nonzero only if $R \leq r \leq 2R$, i.e., $1 \leq \f{r}{R} \leq 2$. Then we have $\f{z}{R} \leq \f{r}{R} \leq 2$. The term $\eta'(Rz)$ will be nonzero only if $1 \leq Rz \leq 2$. Next we observe that
	\begin{align*}
		z \abs{\nabla \psi_R} & \leq \abs{\f{z}{R}} \abs{\eta' \lp \f{r}{R} \rp } + \abs{Rz} \abs{\eta'(Rz)}\\
		& \leq 2 \norm{\eta'}_{L^\infty} + 2 \norm{\eta'}_{L^\infty} =: M.
	\end{align*}
	Note that $M$ is independent of $R$.\\
	
	Let us take $\phi_R := \psi_R z v_z$. By local regularity, $\phi_R$ is an admissible compactly supported test function. We have 
	\begin{align*}
		\nabla \phi_R := z v_z \nabla \psi_R + \psi_R v_z e_N + \psi_R z \nabla v_z. 
	\end{align*}
	Now multiplying $\phi_R$ to \eqref{Conformal equation on the upper half-space}, we have
	\begin{align}
		\int_{\rn_+} \nabla v \cdot \nabla \phi_R dx - \tilde{\la} \int_{\rn_+} z^{-1} \psi_R v v_z dx = \int_{\rn_+} z^{1-\al} \psi_R v^p v_z dx - \int_{\rn_+} z^{1-\beta} \psi_R v^q v_z dx. \label{weak formulation for Pohozaev}
	\end{align}
	Integrating by parts in $z$, we get
	\begin{align*}
		&\int_{\rn_+} \nabla v \cdot \nabla \phi_R dx\\
        & = \int_{\rn_+} z v_z \nabla v \cdot \nabla \psi_R dx + \int_{\rn_+} \psi_R v_z^2 dx + \f{1}{2} \int_{\rn_+} z \psi_R \partial_z  \lp \abs{\nabla v}^2 \rp  dx\\
		& = \int_{\rn_+} z v_z \nabla v \cdot \nabla \psi_R dx + \int_{\rn_+} \psi_R v_z^2 dx - \f{1}{2} \int_{\rn_+} \psi_R \abs{\nabla v}^2 dx - \f{1}{2} \int_{\rn_+} z  \lp \partial_z \psi_R \rp  \abs{\nabla v}^2 dx\\
		& = \int_{\rn_+} z v_z \nabla v \cdot \nabla \psi_R dx + \f{1}{2} \int_{\rn_+} \psi_R v_z^2 dx - \f{1}{2} \int_{\rn_+} \psi_R \abs{\nabla_y v}^2 dx - \f{1}{2} \int_{\rn_+} z  \lp \partial_z \psi_R \rp  \abs{\nabla v}^2 dx.
	\end{align*}
	We observe that every derivative of $\psi_R$ is supported inside
	\begin{align*}
		E_R := \{x \in \rn_+ : r \geq R\} \cup \{x \in \rn_+ : z \leq \f{2}{R}\}.
	\end{align*}
	Therefore the indicator function $\chi_{E_R} \to 0$ pointwise, as $R \to \infty$. Now, by the dominated convergence theorem
	\begin{align*}
		\lim\limits_{R \to \infty} \abs{\int_{\rn_+} z v_z \nabla v \cdot \nabla \psi_R dx} \leq M \lim\limits_{R \to \infty} \int_{E_R} \abs{v_z} \abs{\nabla v} dx \leq M \lim\limits_{R \to \infty} \int_{E_R} \abs{\nabla v}^2 dx = 0.
	\end{align*}
	Also, we will get
	\begin{align*}
		& \lim\limits_{R \to \infty} \int_{\rn_+} \psi_R v_z^2 dx = \int_{\rn_+} v_z^2 dx = G_z,\\
		& \lim\limits_{R \to \infty} \int_{\rn_+} \psi_R \abs{\nabla_y v}^2 dx = \int_{\rn_+} \abs{\nabla_y v}^2 dx = G_y,\\
		& \lim\limits_{R \to \infty} \abs{\int_{\rn_+} z  \lp \partial_z \psi_R \rp  \abs{\nabla v}^2 dx} \leq M \lim\limits_{R \to \infty} \int_{E_R} \abs{\nabla v}^2 dx = 0.
	\end{align*}
	Now we take the limit of other terms in \eqref{weak formulation for Pohozaev}.
	\begin{align*}
		\lim\limits_{R \to \infty} \int_{\rn_+} z^{-1} \psi_R v v_z dx & = \f{1}{2} \lim\limits_{R \to \infty} \int_{\rn_+} z^{-1} \psi_R \partial_z (v^2) dx\\
        & = \f{1}{2} \lim\limits_{R \to \infty} \int_{\rn_+} \psi_R \f{v^2}{z^2} dx - \f{1}{2}  \lim\limits_{R \to \infty} \int_{E_R}  \lp z \partial_z \psi_R \rp  \f{v^2}{z^2} dx\\
		& = \f{1}{2} \int_{\rn_+} \f{v^2}{z^2} dx = \f{1}{2}S.\\
		\lim\limits_{R \to \infty} \int_{\rn_+} z^{1-\al} \psi_R v^p v_z dx & = \f{1}{p+1} \lim\limits_{R \to \infty} \int_{\rn_+} z^{1-\al} \psi_R \partial_z (v^{p+1}) dx\\
		&  = \f{\al-1}{p+1} \lim\limits_{R \to \infty} \int_{\rn_+} \psi_R \f{v^{p+1}}{z^\al} dx - \f{1}{p+1}  \lim\limits_{R \to \infty} \int_{E_R}  \lp z \partial_z \psi_R \rp  \f{v^{p+1}}{z^\al} dx\\
		& = \f{\al - 1}{p+1} \int_{\rn_+} \f{v^{p+1}}{z^\al} dx = \f{\al - 1}{p+1} P.
	\end{align*}
	Similarly, we have
	\begin{align*}
		\lim\limits_{R \to \infty} \int_{\rn_+} z^{1-\beta} \psi_R v^q v_z dx = \f{\beta - 1}{q+1} \int_{\rn_+} \f{v^{q+1}}{z^\beta} dx = \f{\beta - 1}{q+1} Q.
	\end{align*}
	Combining all, the equation \eqref{weak formulation for Pohozaev} becomes
	\begin{align}
		\f{1}{2} G_z - \f{1}{2} G_y - \f{\tilde{\la}}{2} S - \f{\al - 1}{p+1} P + \f{\beta - 1}{q+1} Q = 0. \label{Pohozaev identity} 
	\end{align}
    This is the required \textbf{Pohozaev identity}.

    \medskip

	Now we multiply \eqref{Weak formula} by $\f{N-2}{2}$ and add it to \eqref{Pohozaev identity} to get
	\begin{align*}
		& \f{N-3}{2} G_y + \f{N-1}{2} G_z - \tilde{\la} \f{N-1}{2} S -  \lp \f{N-2}{2} + \f{\al - 1}{p+1} \rp  P +  \lp \f{N-2}{2} + \f{\beta - 1}{q+1} \rp  Q = 0\\
		\Rightarrow & \f{N-3}{2} G_y + \f{N-1}{2} G_z - \tilde{\la} \f{N-1}{2} S - \f{N-1}{p+1} P + \f{N-1}{q+1} Q = 0.
	\end{align*}
	Let us denote
	\begin{align*}
		A(v) := \f{1}{2} G_y, \;\; \text{and} \;\; B(v) := \f{1}{2} G_z - \f{\tilde{\la}}{2} S - \f{P}{p+1} + \f{Q}{q+1}.
	\end{align*}
	Then we have $I(v) = A(v) + B(v)$ and 
	\begin{align}
		(N-3) A(v) + (N-1)B(v) = 0. \label{algebraic relationship of A and B}
	\end{align}
	We note that $A(v)>0$. Indeed, if $A(v)=0$, then $\nabla_yv=0$, so $v$ depends only on $z$. Since $v$ is nonzero, integration over $\R^{N-1}$ would then give
    \begin{align*}
        \int_{\rn_+}\f{v^2}{z^2}dx=\infty,
    \end{align*}
    contradicting the Hardy inequality.

    \medskip
	
	Now we scale in $y$-variable, i.e., for $t>0$ define
	\begin{align*}
		v_t(y,z) := v  \lp \f{y}{t}, z \rp.
	\end{align*}
	Then 
	\begin{align*}
		\nabla_y v_t (y,z) = t^{-1} \lp \nabla_y  v  \lp \f{y}{t}, z \rp  \rp , \;\; \text{and} \;\; \partial_z v_t (y,z) = \partial_z  \lp v  \lp \f{y}{t}, z \rp  \rp .
	\end{align*}
	Now, using the change of variable formula, we have
	\begin{align*}
		&\int_{\rn_+} \abs{\nabla_y v_t}^2 dx = t^{N-3} G_y, \; \int_{\rn_+}  \lp \partial_z v_t \rp ^2 dx = t^{N-1} G_z, \; \int_{\rn_+} \f{v_t^2}{z^2} dx = t^{N-1} S,\\
        &\int_{\rn_+} \f{v_t^{p+1}}{z^\al} dx= t^{N-1} P, \; \int_{\rn_+} \f{v_t^{q+1}}{z^\beta} dx= t^{N-1} Q
	\end{align*}
     In particular, $v_t \in \bar X$ for every $t>0$, and 
     \begin{align*}
         I(v_t) = A(v) t^{N-3} + B(v) t^{N-1}.
     \end{align*}

     \medskip

     \textbf{The case $N \geq 4$:} From \eqref{algebraic relationship of A and B} we have
	\begin{align*}
		I(v_t) = A(v) t^{N-3} - \f{N-3}{N-1} A(v) t^{N-1} = A(v) t^{N-3}  \lb 1 - \f{N-3}{N-1}t^2 \rb .
	\end{align*}
	Since $A(v) >0$, it follows that $I(v_t) < 0$, when $t>\sqrt{(N-1)/(N-3)}$. This contradicts the non-negativity of $I$ on $\bar X$.

    \medskip
	
	  \textbf{The case $N=3$:} In this case, \eqref{algebraic relationship of A and B} gives $B(v)=0$, i.e., the energy becomes $I(v_t) = A(v)$, for every $t>0$, and the previous scaling alone does not give negative energy. We first perturb the amplitude of $v$. For $\theta > 0$, we have
	\begin{align*}
		B  \lp \theta v \rp  = \f{\theta^2}{2}  \lp G_z - \tilde{\la} S \rp  - \f{\theta^{p+1}}{p+1} P + \f{\theta^{q+1}}{q+1} Q.
	\end{align*}
	Now
	\begin{align*}
		\f{d}{d\theta} B(\theta v) \vert_{\theta=1} = G_z - \tilde{\la} S - P + Q = - G_y = - 2 A(v) < 0.
	\end{align*}
	Since $B(v) = 0$, there exists $\theta_1 > 1$ such that $B(\theta_1 v) < 0$. Then
	\begin{align*}
		I \lp \theta_1 v_t \rp  = \theta_1^2 A(v) + B  \lp \theta_1 v \rp  t^2.
	\end{align*}
	We can take $t>0$ large enough such that $I \lp \theta_1 v_t \rp  < 0$. Again, this contradicts the non-negativity of $I$ on $\bar X$.  
\end{proof}

\section{Existence result}\label{Sec5}

We have established that $\La\leq\la_1$. In this section, we assume that $\La<\la_1$ and prove that, for every $\la\in(\La,\la_1)$, equation \eqref{(1)} admits a positive radially symmetric energy solution. Together with \Cref{Nonexistence theorem for 1<p<q case}, this identifies $\La$ as the exact lower threshold for the existence of positive energy solutions within the range $\la<\la_1$. The proof combines the existence of a positive Dirichlet solution on a sufficiently large geodesic ball with a radial shooting argument. Throughout this section, we fix $\La<\la<\la_1$.

\medskip

First, we note that for $N\geq 3$, $\la_{p,q}<1\leq\la_1$. Together with the bound $\La>\la_1-\la_{p,q}$ established above, this gives $0<\La<\la<\la_1.$ For $t\geq0$, let us define
\begin{align*}
    g(t)=\la t+t^p-t^q,\qquad G(t)=\int_0^t g(s)\,ds=\f{\la}{2}t^2+\f{t^{p+1}}{p+1}-\f{t^{q+1}}{q+1}.
\end{align*}
Since $\la>0$ and $q>p$, there is a unique $b>1$ satisfying $\la+b^{p-1}-b^{q-1}=0.$ Moreover, $g(t)>0$ for $0<t<b$ and $g(t)<0$ for $t>b$. Consequently, $G$ increases on $[0,b]$ and decreases on $[b,\infty)$. In particular, $G(b)>0$.

\medskip

The corresponding ODE for \eqref{(1)} is
\begingroup
\makeatletter\tagsleft@true\makeatother
\begin{align}
    \begin{cases}
        u_\zeta''(r)+(N-1)\coth r\,u_\zeta'(r)+g\lp u_\zeta(r)\rp=0,\qquad r>0,\\
        u_\zeta(0)=\zeta,\qquad u_\zeta'(0)=0.
    \end{cases}
    \label{ODE equation}
\end{align}
\endgroup
Here, $r$ denotes the hyperbolic distance from the center of symmetry, and $\zeta>0$ is the initial value used in the shooting argument. Let us write the equation in divergence form:
\begin{align*}
    \lp(\sinh r)^{N-1}u_\zeta'(r)\rp'&=-(\sinh r)^{N-1}g\lp u_\zeta(r)\rp,\\
    u_\zeta'(r)&=-\f{1}{(\sinh r)^{N-1}}\int_0^r(\sinh s)^{N-1}g\lp u_\zeta(s)\rp\,ds.
\end{align*}
If $\zeta>b$, then the divergence form shows that $u_\zeta'(r)>0$ as long as $u_\zeta$ remains above $b$. Hence, the solution cannot return to $b$ and satisfies $u_\zeta(r)\geq\zeta>b$ throughout its interval of existence. Such an initial value cannot produce a solution in $H^1(\bn)$. For $\zeta=b$, uniqueness gives the constant solution $u_\zeta\equiv b$, which also does not belong to $H^1(\bn)$. Therefore, the relevant initial values for the shooting argument lie in $(0,b)$. From now on, we restrict ourselves to this interval.

\medskip

We first establish the existence of a positive solution to a Dirichlet problem on a geodesic ball. This will provide an initial value for which the radial solution reaches zero at a finite distance.

\begin{lemma}
	If $\la \in \lp \La, \la_1 \rp$, there exists $R>0$ such that there exists a solution in $H_0^1 \lp B_R \rp  \cap L^{q+1} \lp B_R \rp $ to
	\begingroup
	\makeatletter\tagsleft@true\makeatother
	\begin{align}
		\begin{cases}
			& - \De_{\bn}u - \la u = u^p - u^q \quad \text{in} \; B_R;\\
			 & u = 0 \quad \text{on} \; \partial B_R;\\
			 & u > 0 \quad \text{in} \; B_R.
		\end{cases} \label{Bounded ball problem}
	\end{align}
	\endgroup
\end{lemma}

\begin{proof}
	From the definition \eqref{Definition of Lambda} of $\La$, we argue that for a sufficiently large $R>0$, we obtain a nonnegative radial function $e$, supported inside a geodesic ball $B_R$ such that
	\begin{align*}
		e \in H_0^1 \lp B_R \rp  \cap L^{q+1}  \lp B_R \rp , \quad \text{and} \;\; J(e) < 0.
	\end{align*}
	Note that if $e$ is not radial, then we can take a symmetric decreasing rearrangement of $e$ and the same conclusion holds.

    \medskip
	
	Define
	\begin{align*}
		\tilde{g}(t) = \begin{cases}
			0, \quad & \text{if} \; t \leq 0;\\
			g(t), & \text{if} \; 0 < t < b; \\
			0, & \text{if} \; t \geq b.
		\end{cases} \quad \text{and} \;\; \tilde{G}(t) = \int_0^t \tilde{g}(s) ds.
	\end{align*}
	Since $g(0) = g(b) = 0$, the function $\tilde{g}$ is Lipschitz and bounded. Also, we have
	\begin{align}
		0 \leq \tilde{G}(t) \leq G(b), \quad \forall t \in \R.
	\end{align}
	For $t \geq 0$, we can write
	\begin{align*}
		\tilde{G}(t) = \begin{cases}
			G(t), \quad & \text{if} \; 0 \leq t \leq b;\\
			G(b), & \text{if} \; t \geq b.
		\end{cases}
	\end{align*}
	Since $G$ decreases after $t=b$, we have $\tilde{G}(t) \geq G(t), \; \forall t \geq 0$. Consider the energy functional
	\begin{align*}
		\Phi_R(u) := \f{1}{2} \int_{B_R} \abs{\nabla_{\bn} u}^2 \dv - \int_{B_R} \tilde{G}(u) \dv.
	\end{align*}
	We observe that since $e$ is nonnegative, $\tilde{G}(e) \geq G(e)$, i.e.,
	\begin{align*}
		\Phi_R(e) \leq J(e) <0.
	\end{align*}
	Let us choose $2<s<\min \{p+1, 2^*\}$. Then for $0 \leq t \leq 1$, we have
	\begin{align*}
		G(t) = \f{\la}{2} t^2 + \f{t^{p+1}}{p+1} - \f{t^{q+1}}{q+1} \leq \f{\la}{2} t^2 + \f{t^{p+1}}{p+1} \leq \f{\la}{2} t^2 + \f{t^s}{2}.
	\end{align*}
	For $|t| \geq 1$, since $\tilde{G}$ is bounded, there exists $C > 0$ such that
	\begin{align*}
		\tilde{G}(t) \leq \f{\la}{2} t^2 + C \f{|t|^s}{2}.
	\end{align*}
	For $t < 0$, $\tilde{G}(t) = 0$. Hence, there exists a constant $C > 0$ such that
	\begin{align*}
		\tilde{G}(t) \leq \f{\la}{2} t^2 + C \f{|t|^s}{2}, \;\; \forall \; t \in \R.
	\end{align*}
	Let $X_R = H_{0,r}^1 \lp B_R \rp $, with the squared norm $\norm{u}^2_X = \int_{B_R} \abs{\nabla_{\bn}u}^2 \dv$. Then from the definition of $\la_1$, we have
	\begin{align*}
		\la_1 \leq \inf_{u \in X_R \setminus \{0\}} \f{\int_{B_R} \abs{\nabla_{\bn}u}^2 \dv}{\int_{B_R} u^2 \dv} \; \Rightarrow \; \la \int_{B_R} u^2 \dv \leq \f{\la}{\la_1} \int_{B_R} \abs{\nabla_{\bn}u}^2 \dv.
	\end{align*}
	This implies
	\begin{align*}
		\Phi_R(u) \geq \f{1}{2}  \lp 1 - \f{\la}{\la_1} \rp  \norm{u}_X^2 - C \int_{B_R} |u|^s \dv \geq \f{1}{2}  \lp 1 - \f{\la}{\la_1} \rp  \norm{u}_X^2 - C_R \norm{u}_X^s.
	\end{align*}
	Since $s>2$, there exist $\rho, \eta > 0$ with $0<\rho < \norm{e}_X$ such that
	\begin{align*}
		\norm{u}_X = \rho \; \Rightarrow \; \Phi_R(u) \geq \eta > 0.
	\end{align*}
	Hence $\Phi_R : X_R \to \R$ has mountain pass geometry. Also, we observe that
	\begin{align*}
		\Phi_R(u) = \f{1}{2} \norm{u}_X^2 - \int_{B_R} \tilde{G}(u) \dv \geq \f{1}{2} \norm{u}_X^2 - G(b) \ \mathrm{Vol}  \lp B_R \rp .
	\end{align*}
	Therefore any $(\mathrm{PS})_c$ sequence $\{u_n\}$ is bounded and passing to a subsequence, there exists $u \in X_R$ such that
	\begin{align*}
		& u_n \rightharpoonup u \quad \text{in} \; X_R,\\
		& u_n \to u \quad \text{in} \; L^2 \lp B_R \rp .
	\end{align*}
	Since $\tilde{g}$ is bounded we have
	\begin{align*}
		\abs{\int_{B_R} \tilde{g}(u_n)  \lp u_n - u \rp  \dv} \leq \norm{\tilde{g}}_{L^\infty}  \lp \mathrm{Vol}  \lp B_R \rp  \rp ^{\f{1}{2}} \norm{u_n - u}_{L^2 \lp B_R \rp } = o(1).
	\end{align*}
	From the Palais-Smale properties, we get
	\begin{align*}
		\Phi_R'(u_n)  \lb u_n - u \rb  = o(1) \; \Rightarrow \; \int_{B_R} \nabla_{\bn} u_n \cdot \nabla_{\bn}  \lp u_n -u \rp  \dv = o(1).
	\end{align*}
	Now
	\begin{align*}
		 & \int_{B_R} \nabla_{\bn} u_n \cdot \nabla_{\bn}  \lp u_n -u \rp  \dv = \int_{B_R} \abs{\nabla_{\bn}  \lp u_n - u \rp }^2 \dv + \int_{B_R} \nabla_{\bn} u \cdot \nabla_{\bn}  \lp u_n -u \rp  \dv\\
         \Rightarrow \; & \lim_{n \to \infty} \int_{B_R} \abs{\nabla_{\bn}  \lp u_n - u \rp }^2 \dv = 0
	\end{align*}
	Hence $u_n \to u$ in $X_R$, i.e., $\Phi_R$ satisfies the $(\mathrm{PS})_c$ condition. Then by the mountain pass theorem there exists $U (\neq 0) \in X_R$ such that $\Phi_R'(U) = 0$. Also, from the principle of symmetric criticality $U \in H_0^1 \lp B_R \rp $ satisfies the following:
	\begingroup
	\makeatletter\tagsleft@true\makeatother
	\begin{align}
		\begin{cases}
			& - \De_{\bn}U = \tilde{g}(U) \quad \text{in} \; B_R;\\
			& U = 0 \quad \text{on} \; \partial B_R.
		\end{cases} \label{Solution for the truncated equation}
	\end{align}
	\endgroup
	Since $\tilde{g}(u) = 0$, whenever $u \leq 0$, testing \eqref{Solution for the truncated equation} by $U^-$ we get
	\begin{align*}
		\int_{B_R} \abs{\nabla_{\bn} U^-}^2 \dv = 0.
	\end{align*}
	Thus $U \geq 0$ in $B_R$. Similarly, testing by $(U-b)^+$ gives
    \begin{align*}
        \int_{B_R}\abs{\nabla_{\bn}(U-b)^+}^2\dv=0,
    \end{align*}
    so $U\leq b$. Consequently, $\tilde g(U)=g(U)$, and $U$ solves the original equation on $B_R$. Since $U$ is bounded, elliptic regularity applies. Moreover, $g(U)\geq0$ for $0\leq U\leq b$, and the strong maximum principle gives $U>0$ in $B_R$.

    Finally, let $W=b-U\geq0$. Since $g(b)=0$, we have
    \begin{align*}
        -\De_{\bn}W+c(x)W=0,
    \end{align*}
    where $c(x)=g(U(x))/(b-U(x))$ when $U(x)<b$, extended by $-g'(b)$ when $U(x)=b$. This coefficient is bounded and nonnegative. Since $W=b$ on $\partial B_R$, the strong maximum principle gives $W>0$ in $B_R$. Therefore $0<U<b$ in $B_R$.
\end{proof}

\begin{lemma}\label{Behavior of initial value solutions}
	Let $\zeta \in (0,b)$, then the solution $u_\zeta$ of ODE \eqref{ODE equation} either crosses zero or stays positive in $(0,\infty)$ and $\lim\limits_{r \to \infty} u_\zeta(r) = 0$. Moreover, $u_\zeta'(r) < 0$ for as long as $u_\zeta$ remains positive.
\end{lemma}

\begin{proof}
	In the divergence form, the ODE \eqref{ODE equation} is
	\begin{align*}
		 u_\zeta'(r) = - \f{1}{ \lp \sinh r \rp ^{N-1}} \int_0^r  \lp \sinh s \rp ^{N-1} g  \lp u_\zeta(s) \rp  ds.
	\end{align*}
	Therefore $u_\zeta' (r) < 0$, for small positive $r$. Suppose $u_\zeta'$ first becomes zero at $r_0 > 0$, while $u_\zeta > 0$. Then for every $r \in (0,r_0)$, we have $0 < u_\zeta(r) \leq \zeta < b$, i.e., $g  \lp u_\zeta(r) \rp  > 0$. Hence, we get $u_\zeta'(r_0) < 0$, which is a contradiction. Therefore $0 < u_\zeta(r) \leq \zeta$ and $u_\zeta'(r) < 0$ for as long as $u_\zeta$ remains positive.

    \medskip

Let us define the Lyapunov energy functional
\begin{align*}
	&E_\zeta (r) = \f{1}{2}  \lp u_\zeta'(r) \rp ^2 + G  \lp u_\zeta(r) \rp \\
	\Rightarrow & E'_\zeta(r) = u'_\zeta(r) \ u''_\zeta(r) + g  \lp u_\zeta(r) \rp  u'_\zeta(r) = - (N-1) \coth r  \lp u'_\zeta(r) \rp ^2 \leq 0.
\end{align*}
Therefore $\f{1}{2}  \lp u_\zeta'(r) \rp ^2 + G  \lp u_\zeta(r) \rp  = E_\zeta(r) \leq E_\zeta(0) = \f{1}{2}  \lp u_\zeta'(0) \rp ^2 + G  \lp u_\zeta(0) \rp  = G(\zeta)$. Since $G$ is nonnegative on $[0,b]$, we have $ \lp u_\zeta'(r) \rp ^2 \leq 2 G(\zeta)$, for every $r>0$. Thus, neither $u_\zeta$ nor its derivative can blow up while $u_\zeta$ is positive.

\medskip

Let $u_\zeta (r_1) = 0$, where $r_1 > 0$ is the first zero. Then from the divergence form, we argue $u'_\zeta(r_1) < 0$. Therefore, $u_\zeta$ crosses zero if it touches zero.

\medskip

If $u_\zeta$ never crosses zero, then it is positive and decreasing. Hence, we argue $\lim\limits_{r \to \infty} u_\zeta (r) = l \in [0,\zeta)$. If possible let $l \neq 0$, then $g(l) > 0$. Thus there exists $r_2 > 0$ and $K > 0$ such that $g  \lp u_\zeta(r) \rp  \geq K$, for every $r \geq r_2$. Now for $r > r_2$, we get
\begin{align*}
	u_\zeta'(r) & = - \f{1}{ \lp \sinh r \rp ^{N-1}} \int_0^r  \lp \sinh s \rp ^{N-1} g  \lp u_\zeta(s) \rp  ds\\
	& \leq - \f{1}{ \lp \sinh r \rp ^{N-1}} \int_{r_2}^r  \lp \sinh s \rp ^{N-1} g  \lp u_\zeta(s) \rp  ds \leq - \f{K}{ \lp \sinh r \rp ^{N-1}} \int_{r_2}^r  \lp \sinh s \rp ^{N-1} ds.
\end{align*}
Now using L'Hospital's rule, we observe that
\begin{align*}
	\lim\limits_{r \to \infty} \f{\int_{r_2}^r  \lp \sinh s \rp ^{N-1} ds}{ \lp \sinh r \rp ^{N-1}} = \lim\limits_{r \to \infty} \f{ \lp \sinh r \rp ^{N-1}}{(N-1)  \lp \sinh r \rp ^{N-2} \cosh r} = \lim\limits_{r \to \infty} \f{\tanh r}{N-1} = \f{1}{N-1}.
\end{align*}
Therefore $u'_\zeta(r) \leq - \f{K}{2(N-1)}$, for sufficiently large $r$. Hence $\lim\limits_{r \to \infty} u_\zeta(r) < 0$. This is a contradiction.

\end{proof}

By the preceding lemma, every initial value $\zeta\in(0,b)$ produces a solution that either crosses zero at a finite distance or remains positive and decreases to zero at infinity. However, convergence to zero alone does not ensure that the solution belongs to the energy space. We therefore need to distinguish the positive solutions according to their rate of decay.

\medskip

Recall that the hyperbolic volume element in radial coordinates is $(\sinh r)^{N-1}\,dr\,d\sigma$. Thus, an estimate of the form
\begin{align*}
    u_\zeta(r)\leq C e^{-\nu r},\qquad \nu>\f{N-1}{2},
\end{align*}
for sufficiently large $r$ ensures that $u_\zeta\in L^2(\bn)$. To obtain such an estimate, it is convenient to consider the logarithmic derivative
\begin{align*}
    v_\zeta(r):=-\f{u_\zeta'(r)}{u_\zeta(r)},
\end{align*}
which is well defined and positive for $r>0$ as long as $u_\zeta$ remains positive. Indeed, if $v_\zeta(r)\geq\nu$ for every $r\geq r_0$, then
\begin{align*}
    u_\zeta(r)=u_\zeta(r_0)\exp\lp-\int_{r_0}^r v_\zeta(s)\,ds\rp\leq u_\zeta(r_0)e^{-\nu(r-r_0)}.
\end{align*}

Keeping this observation in mind, we set up the shooting argument. We will construct two nonempty, open, and mutually disjoint subsets of initial values. The first consists of initial values whose solutions cross zero, while the second consists of those whose solutions remain positive but decay too slowly to belong to $L^2(\bn)$. We will then show that an initial value outside both sets produces a positive energy solution.

For $r>0$, $v_\zeta(r) > 0$ before any crossings of $u_\zeta$, taking the derivative of $v_\zeta$, we have
\begin{align*}
	v'_\zeta = - \f{u''_\zeta}{u_\zeta} + \f{ \lp u'_\zeta \rp ^2}{u_\zeta^2} \; \Rightarrow \; - \f{u''_\zeta}{u_\zeta} = v'_\zeta - v_\zeta^2.
\end{align*}
When $u_\zeta>0$, we can rewrite the ODE \eqref{ODE equation} to be
\begin{align*}
	&- \f{u''_\zeta}{u_\zeta} = (N-1) \coth r \f{u'_\zeta}{u_\zeta} + \la + u_\zeta^{p-1} - u_\zeta^{q-1}\\
	\Rightarrow \; & v'_\zeta = v_\zeta^2 - (N-1) \coth r v_\zeta + \la + u_\zeta^{p-1} - u_\zeta^{q-1}.
\end{align*}
 Let us consider $\mu = \f{(N-1) + \sqrt{\la_1 - \la}}{2}$ and choose $\delta \in (0,1)$ such that $\delta^{p-1} < \f{\la_1 - \la}{2}$ and define a region
\begin{align*}
	\mathcal{D} := \{ u_\zeta(r), v_\zeta(r) : 0 < u_\zeta(r) \leq \delta, \; 0 \leq v_\zeta(r) \leq \mu \}.
\end{align*}

\begin{lemma}
	Let $u_\zeta$ be a solution to the ODE \eqref{ODE equation}. If it enters the interior of the region $\mathcal{D}$, then it stays in the region.
\end{lemma}

\begin{proof}
	If $v_\zeta(r) = 0$ and $0 < u_\zeta(r) \leq \delta$, we have
	\begin{align*}
		v'_\zeta(r) = \la + u_\zeta(r)^{p-1} - u_\zeta(r)^{q-1} > 0,
	\end{align*}
    since $\la >0, 1<p<q$, and $\delta < 1$.

    \medskip
    
    If $v_\zeta(r) = \mu$ and $0 < u_\zeta(r) \leq \delta$, we have
	\begin{align*}
		v'_\zeta(r) & = \mu^2 - (N-1) \coth r \mu + \la + u_\zeta(r)^{p-1} - u_\zeta(r)^{q-1}\\
		& \leq \mu^2 - (N-1) \mu + \la + \delta^{p-1} \quad  \lb \; \coth r \geq 1, \; u_\zeta \leq \delta \; \rb \\
		& = - \frac{3}{4} (\la_1 - \la) + \delta^{p-1} < - \f{\la_1 - \la}{4} < 0.
	\end{align*}
    Thus the trajectory cannot leave the region through $v_\zeta = 0$ or $v_\zeta = \mu$.

    \medskip

    While $v_\zeta(r) \geq 0$, we have $u'_\zeta(r) = - v_\zeta(r) u_\zeta(r) \leq 0$, i.e., $u_\zeta(r) \leq \delta$, so the trajectory cannot leave through $u_\zeta = \delta$. Let $r_0$ is the first instant when $u_\zeta(r)$ enters the region $\mathcal{D}$. If $v_\zeta(r) \leq \mu$, we have
	\begin{align*}
		u_\zeta(r) = u_\zeta(r_0) exp  \lp - \int_{r_0}^r v_\zeta(s) ds \rp  \geq u_\zeta(r_0) e^{-\mu(r-r_0)} > 0. 
	\end{align*}
	Hence $u_\zeta(r)$ can not be zero at any finite $r$, i.e., it stays in the region $\mathcal{D}$ for every $r \geq r_0$.
\end{proof}

\begin{remark}
	If $u_\zeta$ is positive upto $r_0$ and satisfies $0 < u_\zeta(r_0) < \delta$ and $0 < v_\zeta(r_0) < \mu$, then it never crosses zero.
\end{remark}

Let $I =  \lp 0,b \rp $. Let us define two subsets of initial values to be
\begin{align*}
	I_-  & = \{\zeta \in I : \exists r_0 > 0 \; \text{such that} \; u_\zeta(r_0) = 0 \; \text{and} \; u'_\zeta(r) < 0, \; \forall r \in (0,r_0)\};\\
	I_+ & = \{\zeta \in I : \exists r_0 > 0 \; \text{such that} \; u_\zeta > 0 \; \text{on} \; [0,r_0], \; 0 < u_\zeta(r_0) < \delta, \; 0 < v_\zeta(r_0) < \mu\}
\end{align*}

\begin{lemma}
	$I_-$ and $I_+$ are nonempty open subsets of $I$. Moreover $I_- \cap I_+ = \emptyset$.
\end{lemma}

\begin{proof}
	\textbf{Proof of $I_-$ is nonempty:}
	Recall that $U$ is a solution to
	\begin{align*}
		\begin{cases}
			& - \De_{\bn}u - \la u = u^p - u^q \quad \text{in} \; B_R;\\
			& u = 0 \quad \text{on} \; \partial B_R;\\
			& u > 0 \quad \text{in} \; B_R.
		\end{cases}
	\end{align*}
	Also, we had $0 < U < b$. Let $\zeta_R = U(0) = \max_{B_R} U$, then $\zeta_R < b$. Consequently $\zeta_R \in I_-$ i.e., $I_-$ is nonempty.

    \medskip
	
	\textbf{Proof of $I_-$ is open:} Let $\zeta_0 \in I_-$. Then there exists $r_0$ such that $u_{\zeta_0}(r_0) = 0 \; \text{and} \; u'_{\zeta_0}(r) < 0, \; \forall r \in (0,r_0)$. This implies there exists a point $r_1 > r_0$ such that $u_{\zeta_0}(r_1) < 0$. Continuous dependence on initial data implies that for all solutions $u_\zeta$ with $\zeta$ in some neighborhood of $\zeta_0$, we will have $u_\zeta  \lp r_\zeta \rp  < 0$, for some $r_\zeta > 0$. Hence $u_\zeta$ must cross zero in $(0,r_\zeta)$. Therefore $\zeta \in I_-$, i.e., $I_-$ is open.

    \medskip
	
	\textbf{Proof of $I_+$ is nonempty:} Let $\zeta \in (0,\delta)$. Then for sufficiently small $r>0$, we have $0 < u_\zeta(r) < \delta$. Now, from the divergence form, we have
	\begin{align*}
		& u'_\zeta(r) = - \f{1}{ \lp \sinh r \rp ^{N-1}} \int_0^r  \lp \sinh s \rp ^{N-1} g  \lp u_\zeta(s) \rp  ds\\
		\Rightarrow \; & \lim\limits_{r \to 0} - \f{u_\zeta'(r)}{r} = \lim\limits_{r \to 0} \f{\int_0^r  \lp \sinh s \rp ^{N-1} g  \lp u_\zeta(s) \rp  ds}{r  \lp \sinh r \rp ^{N-1}} \\
		& \hspace*{1.9cm} = \lim\limits_{r \to 0} \f{ \lp \sinh r \rp ^{N-1} g  \lp u_\zeta(r) \rp }{ \lp \sinh r \rp ^{N-1} + (N-1)r  \lp \sinh r \rp ^{N-2} \cosh r}\\
		& \hspace*{1.9cm} =  \lim\limits_{r \to 0} \f{g  \lp u_\zeta(r) \rp }{1 + (N-1)r \coth r} = \f{g(\zeta)}{N} > 0.
	\end{align*}
	This implies as $r \to 0$
	\begin{align*}
		- u'_\zeta(r) = \f{g(\zeta)}{N}r + o(r) \; \Rightarrow \; - \f{u'_\zeta(r)}{u_\zeta(r)} = \f{g(\zeta)}{N \zeta} r + o(r).
	\end{align*}
	Therefore, for sufficiently small $r>0$, $0 < v_\zeta (r) < \mu$. Hence $(0,\delta) \subset I_+$.

    \medskip
	
	\textbf{Proof of $I_+$ is open:} Let $\zeta_0 \in I_+$ and $r_0$ as per the definition. Then again, using the continuous dependence of initial data property, for all solutions $u_\zeta$ with $\zeta$ in some neighborhood of $\zeta_0$, we will have $u_\zeta > 0 \; \text{on} \; [0,r_0], \; 0 < u_\zeta(r_0) < \delta, \; 0 < v_\zeta(r_0) < \mu$. Thus $I_+$ is open.

    \medskip
	
	\textbf{Proof of $I_- \cap I_+ = \emptyset$:} It is clear from the previous remark.
\end{proof}

\begin{lemma}
	The initial values from $I_-$ and $I_+$ do not produce a positive solution to \eqref{(1)}.
\end{lemma}

\begin{proof}
	For $I_-$ it is straight forward, else it will contradict the maximum principle for the positive solution of \eqref{(1)}.

\medskip

Let $\zeta \in I_+$, then after entering the region $\mathcal{D}$, we have $0 < u_\zeta \leq \delta$ and $0 \leq v_\zeta \leq \mu$. Recall that $\f{N-1}{2} < \mu < N-1$. Let us set $\kappa = (N-1) - \mu$. Then we get $0 < \kappa < \f{N-1}{2} < \mu$. Now we observe that whenever $v_\zeta \in  \lb \kappa, \mu \rb $,
	\begin{align*}
		 v'_\zeta & = v_\zeta^2 - (N-1) \coth r v_\zeta + \la + u_\zeta^{p-1} - u_\zeta^{q-1}\\
		& =  \lp v_\zeta - \kappa \rp   \lp v_\zeta - \mu \rp  + (\kappa + \mu) v_\zeta - \kappa \mu - (N-1) \coth r v_\zeta + \la + u_\zeta^{p-1} - u_\zeta^{q-1}\\
		& =  \lp v_\zeta - \kappa \rp   \lp v_\zeta - \mu \rp  + (N-1) v_\zeta -  \lp (N-1)\mu - \mu^2 - \la \rp  - (N-1) \coth r v_\zeta + u_\zeta^{p-1} - u_\zeta^{q-1}\\
		& =   \lp v_\zeta - \kappa \rp   \lp v_\zeta - \mu \rp  - \frac{3}{4}(\la_1-\la) - (N-1)  \lp \coth r - 1 \rp v_\zeta + u_\zeta^{p-1} - u_\zeta^{q-1} \\
		& \leq - \frac{3}{4} (\la_1-\la) + \delta^{p-1} \;\; \quad  \lb  \;   \lp v_\zeta - \kappa \rp   \lp v_\zeta - \mu \rp  \leq 0, \; \coth r \geq 1, \; u_\zeta < \delta \;  \rb \\
		& < - \f{\la_1 - \la}{4}.
	\end{align*}
    Consequently, $v_\zeta$ can not stay inside $ \lb \kappa, \mu \rb $ indefinitely. It must go below $\kappa$ in finite $r$. Moreover, when $v_\zeta = \kappa$, we have
    \begin{align*}
        v_\zeta' < - \f{\la_1 - \la}{4} < 0,
    \end{align*}
    so $v_\zeta$ cannot cross the level $\kappa$ upwards. Therefore, there exists $r_0 > 0$ such that $0 < v_\zeta (r) \leq \kappa < \f{N-1}{2}, \; \forall r \geq r_0$. Hence 
    \begin{align*}
		\f{u'_\zeta(r)}{u_\zeta(r)} \geq - \kappa \; \Rightarrow \; u_\zeta (r) \geq u_\zeta(r_0) e^{-\kappa(r-r_0)} \; \Rightarrow \; u_\zeta \notin L^2 \lp \bn \rp .
	\end{align*} 
\end{proof}

\begin{theorem}\label{Existence theorem for 1<p<q case}
	Let $\la \in  \lp \La, \la_1 \rp $, the equation \eqref{(1)} possesses a positive solution.  
\end{theorem}

\begin{proof}
    Let $I=(0,b)$. Since $I_-$ and $I_+$ are nonempty, disjoint, and relatively open subsets of the connected interval $I$, they cannot cover $I$. Therefore,
    \begin{align*}
        I_0:=I\setminus(I_-\cup I_+)\neq\emptyset.
    \end{align*}
    Choose $\zeta\in I_0$. Since $\zeta\notin I_-$, \Cref{Behavior of initial value solutions} gives
    \begin{align*}
        u_\zeta(r)>0,\qquad u_\zeta'(r)<0,\qquad \forall r>0,\qquad \lim_{r\to\infty}u_\zeta(r)=0.
    \end{align*}
    Hence there exists $r_0>0$ such that $0<u_\zeta(r)<\delta$ for every $r\geq r_0$. Since $\zeta\notin I_+$ and $v_\zeta(r)>0$, we must have
    \begin{align*}
        v_\zeta(r)=-\f{u_\zeta'(r)}{u_\zeta(r)}\geq\mu,\qquad \forall r\geq r_0.
    \end{align*}
    Integrating this inequality, we obtain
    \begin{align*}
        u_\zeta(r)=u_\zeta(r_0)\exp\lp-\int_{r_0}^r v_\zeta(s)\,ds\rp\leq u_\zeta(r_0)e^{-\mu(r-r_0)},\qquad r\geq r_0.
    \end{align*}
    Thus, the radial function $U(x):=u_\zeta(d_{\bn}(0,x))$ belongs to $L^2(\bn)$. The initial condition $u_\zeta'(0)=0$ ensures regularity at the center, so $U$ is a positive classical solution of
    \begin{align*}
        -\De_{\bn}U=g(U)\quad\text{in }\bn.
    \end{align*}

    We next show that $\abs{\nabla_{\bn}U} \in L^2(\bn)$. Since $0<U\leq\zeta<b$, there exists $C>0$ such that $\abs{g(U)}\leq CU.$ Let us choose cutoff functions $\chi_R\in C_c^\infty(\bn)$ such that $0\leq\chi_R\leq1$, $\chi_R=1$ on $B_R$, $\chi_R=0$ outside $B_{R+1}$, and $\abs{\nabla_{\bn}\chi_R}\leq C_0$, where $C_0$ is independent of $R$. Testing the equation by $\chi_R^2U$, we obtain
    \begin{align*}
        \int_{\bn}\chi_R^2\abs{\nabla_{\bn}U}^2\dv+2\int_{\bn}\chi_RU\,\nabla_{\bn}U\cdot\nabla_{\bn}\chi_R\,\dv=\int_{\bn}g(U)\chi_R^2U\,\dv.
    \end{align*}
    Using Young's inequality, we get
    \begin{align*}
        \f12\int_{\bn}\chi_R^2\abs{\nabla_{\bn}U}^2\dv&\leq C\int_{\bn}\chi_R^2U^2\dv+2\int_{\bn}U^2\abs{\nabla_{\bn}\chi_R}^2\dv\\
        &\leq(C+2C_0^2)\int_{\bn}U^2\dv.
    \end{align*}
    The right-hand side is finite and independent of $R$. Since $\chi_R=1$ on $B_R$, letting $R\to\infty$ gives $\abs{\nabla_{\bn}U} \in L^2(\bn)$. Therefore $U\in H^1(\bn)$.

    \medskip

    Finally, the boundedness of $U$ and its $L^2$ integrability imply
    \begin{align*}
        \int_{\bn}U^{p+1}\dv\leq\zeta^{p-1}\int_{\bn}U^2\dv<\infty,\qquad \int_{\bn}U^{q+1}\dv\leq\zeta^{q-1}\int_{\bn}U^2\dv<\infty.
    \end{align*}
    Hence $U$ is a positive radially symmetric energy solution to \eqref{(1)}.
\end{proof}

\section{Comparison between $\La$ and $\la_1$}\label{Sec6}

The existence result in \Cref{Sec5} leaves open whether the interval $(\La, \la_1)$ is nonempty. For each fixed $q>1$, we construct a test function such that the value of the quotient in the definition of $\La$, \eqref{Definition of Lambda} is strictly below $\la_1$ when $p>1$ is sufficiently close to $1$. In contrast, for the cubic-quintic nonlinearity $u^3-u^5$, we show that $\mathcal{R}(u) \geq \la_1$ for every nonzero $u \in X$. Since $\La \leq \la_1$, it follows that $\La (N,3,5) = \la_1$ for $N \geq 3$, so the interval for the existence $(\La, \la_1)$ is empty.

\subsection{The case when $\La < \la_1$} 

Let us fix $q>1$ and set $\delta = 1 - \f{2}{q+1} = \f{q-1}{q+1} > 0$. From the definition of $\la_1$, we can choose $\psi \in C_c^\infty(\bn) \setminus \{0\}$ such that $\norm{\psi}_{L^\infty} = 1$ and 
\begin{align*}
    \f{\int_{\bn} \abs{\nabla_{\bn} \psi}^2 \dv}{\int_{\bn} \psi^2 \dv} < \la_1 + \f{\delta}{4}.
\end{align*}
Since $\norm{\psi}_{L^\infty} = 1$, we have $|\psi|^{q+1} \leq \psi^2$ in $\bn$, i.e.,
\begin{align*}
    \f{2}{q+1} \f{\int_{\bn}|\psi|^{q+1} \dv}{\int_{\bn} \psi^2 \dv} \leq \f{2}{q+1} = 1- \delta.
\end{align*}

Also we observe that as $p \to 1$ we have $|\psi(x)|^{p+1} \to \psi(x)^2$ for every $x \in \bn$. Moreover, $0 \leq |\psi|^{p+1} \leq \psi^2$. Then from the dominated convergence theorem, we get
\begin{align*}
    \lim_{p \to 1} \int_{\bn} |\psi|^{p+1} \dv = \int_{\bn} \psi^2 \dv, \; \text{i.e.,} \; \lim_{p \to 1} \f{2}{p+1} \f{\int_{\bn} |\psi|^{p+1} \dv}{\int_{\bn} \psi^2 \dv} = 1.
\end{align*}
Now we can choose $p_0 \in (1,q)$ such that for every $p \in (1, p_0)$,
\begin{align*}
    \f{2}{p+1} \f{\int_{\bn} |\psi|^{p+1} \dv}{\int_{\bn} \psi^2 \dv} > 1 - \f{\delta}{4}.
\end{align*}
Now we get
\begin{align*}
    \mathcal{R}(\psi) & = \f{\int_{\bn} \abs{\nabla_{\bn} \psi}^2 \dv}{\int_{\bn} \psi^2 \dv} - \f{2}{p+1} \f{\int_{\bn} |\psi|^{p+1} \dv}{\int_{\bn} \psi^2 \dv} + \f{2}{q+1} \f{\int_{\bn}|\psi|^{q+1} \dv}{\int_{\bn} \psi^2 \dv}\\
    & < \lp \la_1 + \f{\delta}{4} \rp  - \lp 1 - \f{\delta}{4} \rp + \lp 1- \delta \rp = \la_1 - \f{\delta}{2}.
\end{align*}
Hence $\La < \la_1$, whenever $p < p_0$.\\

\subsection{The case when $\La = \la_1$} Let $N \geq 3$, $p = 3$, and $q=5$. We again use the upper half-space model of the hyperbolic space; we write $x = (y,z) \in \R^{N-1} \times (0,\infty)$. Now for any $u \in C_c^\infty(\hn) \setminus \{0\}$ we have
\begin{align*}
    \mathcal{R}(u) = \la_1 + \f{\int_{\hn} \abs{\nabla_{\hn}u}^2 \mathrm{~d}V_{\hn} - \la_1 \int_{\hn}u^2 \mathrm{~d}V_{\hn} - \f{1}{2} \int_{\hn}u^4 \mathrm{~d}V_{\hn} + \f{1}{3} \int_{\hn}u^6 \mathrm{~d}V_{\hn}}{\int_{\hn}u^2 \mathrm{~d}V_{\hn}}.
\end{align*}
By doing the integration by parts we have
\begin{align*}
    \int_{\hn} u^2 \mathrm{~d}V_{\hn} = \int_{\rn_+} u^2 z^{-N} dy \ dz = \f{1}{1-N} \int_{\rn_+} u^2 \f{\partial}{\partial z} (z^{1-N}) dy \ dz = \f{2}{N-1} \int_{\hn} z u u_z \mathrm{~d}V_{\hn}.
\end{align*}
Similarly,
\begin{align*}
    \int_{\hn} u^4 \mathrm{~d}V_{\hn} = \f{4}{N-1} \int_{\hn} z u^3 u_z \mathrm{~d}V_{\hn}.
\end{align*}
Now we observe that
\begin{align*}
    \int_{\hn}u^4 \mathrm{~d}V_{\hn} & = \f{4}{N-1} \int_{\hn} u^3 \lp \f{N-1}{2} u - z u_z \rp \mathrm{~d}V_{\hn}\\
    & \leq 2 \int_{\hn} \lp \f{N-1}{2} u - z u_z \rp^2 \mathrm{~d}V_{\hn} + \f{2}{(N-1)^2} \int_{\hn} u^6 \mathrm{~d}V_{\hn}\\
    & = 2 \int_{\hn} \lb \f{(N-1)^2}{4} u^2 - (N-1)zuu_z + z^2 u_z^2 \rb \mathrm{~d}V_{\hn} + \f{2}{(N-1)^2} \int_{\hn} u^6 \mathrm{~d}V_{\hn}\\
    & = 2 \int_{\hn} z^2 u_z^2 \mathrm{~d}V_{\hn} + 2 \int_{\hn} \lb \f{(N-1)^2}{4} u^2 - \f{(N-1)^2}{2} u^2 \rb \mathrm{~d}V_{\hn} + \f{2}{(N-1)^2} \int_{\hn} u^6 \mathrm{~d}V_{\hn}\\
    & = 2 \int_{\hn} z^2 u_z^2 \mathrm{~d}V_{\hn} - 2\la_1 \int_{\hn}u^2 \mathrm{~d}V_{\hn} + \f{2}{(N-1)^2} \int_{\hn} u^6 \mathrm{~d}V_{\hn}.
\end{align*}
This implies
\begin{align*}
    & \int_{\hn} \abs{\nabla_{\hn}u}^2 \mathrm{~d}V_{\hn} - \la_1 \int_{\hn}u^2 \mathrm{~d}V_{\hn} - \f{1}{2} \int_{\hn}u^4 \mathrm{~d}V_{\hn} + \f{1}{3} \int_{\hn}u^6 \mathrm{~d}V_{\hn}\\
    & \geq \int_{\hn} z^2 \lp \abs{\nabla_y u}^2 + u_z^2 \rp \mathrm{~d}V_{\hn} - \la_1 \int_{\hn}u^2 \mathrm{~d}V_{\hn} - \int_{\hn} z^2 u_z^2 \mathrm{~d}V_{\hn} + \la_1 \int_{\hn}u^2 \mathrm{~d}V_{\hn}\\
    & \;\;\; - \f{1}{(N-1)^2} \int_{\hn} u^6 \mathrm{~d}V_{\hn} + \f{1}{3} \int_{\hn}u^6 \mathrm{~d}V_{\hn}\\
    & = \int_{\hn} z^2 \abs{\nabla_y u}^2 \mathrm{~d}V_{\hn} + \lp \f{1}{3} - \f{1}{(N-1)^2} \rp \int_{\hn} u^6 \mathrm{~d}V_{\hn} \geq 0.
\end{align*}
Since $C_c^\infty(\hn)$ is dense in $X$, we have $\La \geq \la_1$. Hence from the \Cref{Lambda is less or equal to lambda_1}, we conclude that $\La = \la_1$ whenever $N \geq 3$, $p=3$, and $q=5$.

\medskip

\textbf{Acknowledgment.} The authors would like to thank Dr. Debabrata Karmakar (TIFR CAM) for all the valuable discussions.

\medskip

\textbf{Funding.} The first author got partial support from ANRF MATRICS, grant No. MTR/2023/000776, The Ministry of Education, Govt. of India.

\medskip

\textbf{Competing interests.} The authors have no competing interests to declare.

\medskip

\textbf{Data availability.} No data was used for the research described in the article.

\bibliographystyle{alpha}
\bibliography{References}

\end{document}